%% file: Liesen_manuscript.tex
\pdfoutput=1
\documentclass[preprint,12pt]{elsarticle}
\usepackage[T1]{fontenc}
\usepackage{lmodern}
\usepackage{microtype}
\usepackage{amsmath,amssymb,amsthm,mathtools}
\usepackage{enumitem}
\usepackage{booktabs}
\usepackage{float}
\usepackage[hidelinks]{hyperref}
\usepackage{array}
\usepackage{graphicx}
\usepackage[section,below]{placeins}
\input{numbers.tex}


\numberwithin{equation}{section}
\newtheorem{theorem}{Theorem}[section]
\newtheorem{lemma}[theorem]{Lemma}
\newtheorem{proposition}[theorem]{Proposition}
\newtheorem{corollary}[theorem]{Corollary}
\newtheorem{remark}[theorem]{Remark}
\newtheorem{example}[theorem]{Example}
\newcommand{\T}{\mathbb T}
\newcommand{\WW}{\mathcal W}
\newcommand{\gap}{\operatorname{gap}_{\max}}
\newcommand{\spec}{\operatorname{spec}}
\newcommand{\argu}{\operatorname{arg}}
\newcommand{\dist}{\operatorname{dist}}
\newcommand{\diag}{\operatorname{diag}}
\newcommand{\Span}{\operatorname{span}}
\newcommand{\mat}[1]{\begin{pmatrix}#1\end{pmatrix}}
\makeatletter\def\ps@pprintTitle{\let\@oddhead\@empty\let\@evenhead\@empty\let\@oddfoot\@empty\let\@evenfoot\@empty}\makeatother
\begin{document}
\begin{frontmatter}
\title{Optimality and information limits of Liesen's spectral-gap bounds for GMRES}
\author{Bruno Carpentieri}
\ead{bruno.carpentieri@unibz.it}
\affiliation{organization={Faculty of Engineering, Free University of Bozen-Bolzano},
             city={Bolzano},
             country={Italy}}
\begin{abstract}
For nonnormal matrices, eigenvalues alone do not determine GMRES convergence. Liesen's a posteriori bounds offer a tractable spectral description of a run through the largest spectral gaps of associated unitary factors. Yet the same GMRES residual history admits unitary representations with different largest gaps and hence bounds of different strength. We ask what bound is strongest within this framework and what incomplete Arnoldi information can certify about the final gap. Using paraorthogonal polynomials, we prove that canonical real-negative phases maximize the largest gap at fixed Schur moduli. Liesen's QR normalization is optimal for its auxiliary residual history. For the original history, we construct an RQ normalization attaining the largest gap among all unitary GMRES-equivalent representations, determined by the residual ratios. In the absence of stagnation, we characterize when Liesen's RQ choice is optimal; in general its bound can be arbitrarily weaker. For a prescribed final Krylov grade, we characterize the exact interval of final canonical gaps compatible with an observed Arnoldi prefix. The interval remains sharp even when the observed Hessenberg prefix is fixed while the matrix and initial residual vary, giving the best possible worst-case accuracy of final-gap estimation from this information and answering a question left open by Liesen. Numerical experiments verify constructive completions, illustrate RQ improvements, and find no predictive advantage for a tested gap-based extrapolation over a residual-history baseline on the problems considered. Together, these results distinguish the strongest spectral-gap bounds supported by complete GMRES residual histories from what incomplete Arnoldi information can certify.
\end{abstract}
\end{frontmatter}

\section{Introduction}
GMRES convergence is not determined by the eigenvalues of a nonnormal matrix \cite{GreenbaumPtakStrakos1996}, and worst-case bounds over all initial residuals can substantially overestimate the behavior of a particular run. GMRES residuals satisfy
\[
\|r_k\|=\min_{p\in\mathcal P_k,\ p(0)=1}\|p(A)r_0\|,
\]
where $\mathcal P_k$ denotes the polynomials of degree at most $k$, so convergence bounds reduce to polynomial approximation problems; the difficulty lies in relating these problems to quantities that can be analyzed or computed for a given run. One line of research examines the freedom in matrices and initial vectors compatible with a prescribed GMRES residual history, including work on convergence curves, GMRES-equivalent operators and Ritz values \cite{GreenbaumPtakStrakos1996,Knizhnerman2000,DuintjerTebbensMeurant2012}. Particularly relevant to the present study is the investigation of the spectra of unitary GMRES-equivalent matrices by Duintjer Tebbens, Meurant, Sadok and Strako\v{s} \cite{DMSS2014}; see also \cite[\S5.7]{MeurantDuintjerTebbens2020}. Unitary representatives are attractive because, unlike for a general nonnormal matrix, the norm of a polynomial in a unitary matrix is determined exactly by its values on the eigenvalues.

Earlier, Liesen \cite{Liesen2000} used associated unitary factors to derive computable convergence bounds for a given GMRES run. His approach forms the starting point of the present work. Since the eigenvalues of a unitary matrix lie on the unit circle, polynomial approximation on the arc complementary to their largest angular spectral gap yields explicit bounds with a geometric convergence factor determined by that gap. The result is an analytically tractable, run-dependent spectral description of GMRES convergence, whose spectral quantities can be approximated from information generated during the Arnoldi iteration, without computing the spectrum of $A$; the bounds need not, however, be tight for the actual residual norms.

Liesen constructs the unitary factors using the Walker--Zhou variant of the Arnoldi process \cite{WalkerZhou1994}, initialized with $Ar_0$. The resulting Hessenberg matrix has a QR factorization $H=QR$, while a related matrix $\hat H$, constructed from the coordinates of $r_0$ in the Walker--Zhou basis \cite[(3.4)]{Liesen2000}, admits an RQ factorization $\hat H=\hat R\hat Q$. Both $Q$ and $\hat Q$ are unitary. Denoting by $\varphi$ and $\hat\varphi$ their respective largest angular spectral gaps, Liesen's Theorem~4.6 gives
\[
\frac{\|r_k\|}{\|r_0\|}\leq\frac{4\kappa(R)}{\gamma^k-1}
\qquad\text{and}\qquad
\frac{\|r_k\|}{\|r_0\|}\leq\frac{4}{\hat\gamma^k-1},
\qquad
\gamma=\sec\frac{\varphi}{4},\quad
\hat\gamma=\sec\frac{\hat\varphi}{4}.
\]
The quantities $\cos(\varphi/4)$ and $\cos(\hat\varphi/4)$ govern the decay of the respective upper bounds with $k$, and larger spectral gaps yield stronger bounds. The RQ construction provides a unitary operator that reproduces the original GMRES residual norms exactly, so its bound requires no triangular-factor conditioning term, whereas the QR bound carries the factor $\kappa(R)$. As Liesen emphasizes, these bounds are \emph{a posteriori} and do not explain GMRES convergence directly in terms of properties of $A$. We refer to them as Liesen's spectral-gap bounds; the gaps themselves are simply the largest angular gaps between consecutive eigenvalues of the associated unitary Hessenberg factors, not a separately named object.

This approach raises two questions of interpretation. First, the unitary representation is not unique: unitary matrices reproducing the same residual history can have different spectra \cite{DMSS2014} and, in particular, different largest gaps (Section~\ref{sec:twohist}). For Liesen's factors, this freedom takes the form of diagonal unitary scalings of the QR and RQ factorizations, which can change the gaps and hence the bounds. A weak bound may therefore reflect a suboptimal representation rather than an inherent limitation of the spectral-gap approach. This raises the question of what largest gap can be attained among unitary representations of the same GMRES residual history, and whether Liesen's normalizations attain that optimum for their respective histories. Second, at an intermediate Arnoldi step only truncated factors and their spectral gaps are available, and whether these reliably approximate the final ones is not known a priori; an apparently stable intermediate gap need not be close to its final value.

Liesen's paper leaves both questions open. He chose nonnegative Givens cosines for $Q$ and a positive diagonal for $\hat R$, observing that these choices typically produced the largest gaps among the normalizations he tested, but did not establish which gap is largest or whether these normalizations are optimal. He also proposed approximating the final gap by the largest gap $\varphi_n$ of the unitary factor available after $n$ Arnoldi steps, and using these approximations as heuristic indicators of subsequent convergence (his Heuristic~5.1). The potential practical interest is illustrated by his preconditioning experiments: for STEAM1, the approximate gaps distinguished ILU(0) from Gauss--Seidel early in the run, before their residual norms had clearly separated, whereas for PDE225 they did not reflect the observed difference between Jacobi and Gauss--Seidel preconditioning \cite[Section~6]{Liesen2000}. Liesen also cautioned that apparent stabilization does not reliably establish the accuracy of the gap approximations, and identified direct bounds on $|\varphi-\varphi_n|$ as an open problem \cite[Section~5.4]{Liesen2000}. We therefore investigate \emph{how far Liesen's spectral-gap bounds can be strengthened through the choice of normalization, and how accurately their spectral parameters can be determined from incomplete Arnoldi information}. Our objective is to establish optimality and information limits for this class of bounds, rather than to develop a new predictor of GMRES convergence.

The tools we use are classical. Under the correspondence between unitary Hessenberg matrices and paraorthogonal polynomials on the unit circle, the eigenvalues of a unitary Hessenberg matrix are the zeros of an associated paraorthogonal polynomial, and these zeros can be described as level crossings of a recursively defined Pr\"ufer phase; this framework and related results on the zero gaps are well established \cite{Gragg1986,Gragg1993,SimonOPUC,Golinskii2002,Simanek2020,Simon2007,Martinez2018,Castillo2019}. Section~\ref{sec:setup} recalls it, together with its dictionary with Liesen's factors. The main tool in our extremal analysis is a centered-interval comparison for the elementary phase maps (Lemma~\ref{lem:center}). Propagated through the recursion, it yields finite-degree extremal results for the largest gap, which answer the first question (Sections~\ref{sec:main}--\ref{sec:rqopt}). Monotonicity of the same recursion with respect to the coefficient moduli, together with an explicit realization of the possible completions by linear systems, answers the second (Sections~\ref{sec:completion} and~\ref{sec:realize}).

\emph{Optimality.} Liesen's QR normalization is already optimal, whereas his RQ normalization need not be. Both conclusions rest on a finite-degree extremal principle. For the nonnegative-cosine QR factor $Q$, the gap containing $-1$ is a largest spectral gap at every finite degree (Theorem~\ref{thm:largest}), and among all configurations with the same Schur-parameter moduli, which are determined by the residual ratios, the canonical configuration with real-negative Verblunsky coefficients maximizes the largest gap (Theorem~\ref{thm:phase}). The QR factor describes an auxiliary GMRES problem with initial residual $Ar_0$, and Liesen's nonnegative-cosine normalization realizes the canonical configuration; hence it maximizes the gap among all diagonal-unitary normalizations, none of which changes $\kappa(R)$ (Corollary~\ref{cor:optimal}).

The RQ factor $\hat Q$ concerns the original residual history (Section~\ref{sec:twohist}), but its positive-diagonal normalization need not realize the canonical configuration. Building on the characterization of unitary GMRES-equivalent matrices by Duintjer Tebbens, Meurant, Sadok and Strako\v{s} \cite[Proposition~2]{DMSS2014}, we construct an optimal RQ normalization, whose gap is the largest attainable by any unitary matrix reproducing the original residual history and is an explicit function of the residual ratios (Proposition~\ref{prop:rqopt}, Corollary~\ref{cor:observed}). In the absence of stagnation, we characterize exactly when Liesen's choice attains this optimum (Theorem~\ref{thm:rqcriterion}). The optimized RQ bound is never weaker than Liesen's and can be computed from the complete original residual history alone (Corollary~\ref{cor:rqbound}), whereas Liesen's normalization can yield an arbitrarily weaker bound, even for a perfectly conditioned normal problem (Example~\ref{ex:rq2x2}).

\emph{Information limits.} For the canonical choice of phases and a prescribed final Krylov grade, an observed Arnoldi prefix determines an exact and sharp interval of possible final gaps (Theorem~\ref{thm:completion}). Every value in this interval is realized by an actual linear system with the same observed Hessenberg prefix; the lower endpoint is attained, and the upper endpoint, the observed gap $\varphi_n$, is approached but not attained when unseen steps remain (Lemma~\ref{lem:realize}, Corollary~\ref{cor:matrixinterval}). Hence, when unseen steps remain, $\varphi_n$ strictly overestimates the final gap $\varphi$, and substituting it into Liesen's a posteriori bound can give an overly favorable assessment of subsequent convergence, without providing a guaranteed bound. Within this information model, the interval width is a sharp bound on the error $\varphi_n-\varphi$, which answers the question left open in Liesen's Section~5.4, and half the width is the smallest possible worst-case error of any estimate based on the observed prefix and final grade (Remark~\ref{rem:minimax}). These conclusions concern all problems compatible with the observed information, not the approximation error for a particular fixed matrix; in particular, an apparent stabilization of $\varphi_n$ does not, by itself, certify its closeness to the final gap. Finally, as an upper enclosure of the final optimal gap, Liesen's truncated RQ construction, even after optimal normalization, is never tighter than the canonical prefix gap computed from the observed residual ratios (Corollary~\ref{cor:order}).

Relative to the work on GMRES-equivalent matrices cited above, our contributions are the finite-degree extremal results obtained through the centered-interval comparison, their consequences for Liesen's normalizations, and the sharp characterization of the final-gap information in an Arnoldi prefix; the latter complements classical results showing that GMRES residual histories can exhibit essentially arbitrary nonincreasing behavior \cite{GreenbaumPtakStrakos1996}. The optimized RQ bound depends only on the complete original GMRES residual history and therefore provides no additional information about $A$ beyond that history; its significance is to identify the strongest bound of Liesen's RQ form supported by the prescribed residual norms. Moreover, an optimal spectral-gap bound need not be sharp for the actual GMRES residuals, and an interval of possible final gaps does not provide a forecast of future convergence.

Section~\ref{sec:setup} recalls the two residual histories, Liesen's unitary factors and the associated paraorthogonal polynomials. Sections~\ref{sec:main}--\ref{sec:rqopt} contain the extremal results and their consequences for the QR and RQ normalizations, and Sections~\ref{sec:completion}--\ref{sec:realize} the completion interval and its sharpness. Section~\ref{sec:jacobi} gives scalar and Jacobi-matrix representations for computing the optimal gaps associated with both residual histories, without forming or diagonalizing the unitary factors, and Section~\ref{sec:gmres} discusses what the results imply, and do not imply, for GMRES. Section~\ref{sec:numerics} reports numerical experiments, including a gap-based convergence extrapolation that does not improve on residual-history baselines in the tested problems, and Section~\ref{sec:discussion} summarizes the implications and open questions.

\section{Hessenberg factors and paraorthogonal polynomials}\label{sec:setup}
This section prepares both research questions. We first recall Liesen's QR construction, determine which GMRES residual history each of his unitary factors represents, and identify what such a history fixes: the moduli of the Schur parameters of a unitary representative, but not their phases (Section~\ref{sec:twohist}). Since changing these phases can change the spectrum and its spectral gaps, we then introduce paraorthogonal polynomials on the unit circle, the tool through which this dependence is analyzed in Sections~\ref{sec:main}--\ref{sec:completion}, and identify the canonical polynomials and representatives that are the candidates for optimality (Section~\ref{sec:popuc}).

Let $A\in\mathbb C^{d\times d}$ be nonsingular and let $r_0\ne0$. We first assume that $r_0$ is cyclic for $A$, so that the Krylov grade is $d$; since $A$ is nonsingular, $Ar_0$ is also cyclic. A smaller grade is treated by restricting the analysis to the invariant Krylov subspace generated by $r_0$.

Liesen's QR factor is defined through the Walker--Zhou (WZ) implementation of GMRES, which applies the Arnoldi process with starting vector $w_1=Ar_0/\|Ar_0\|_2$. For $1\le j\le d-1$ it produces orthonormal vectors $W_{j+1}=[w_1,\dots,w_{j+1}]$ and an unreduced upper Hessenberg matrix $\bar H_j\in\mathbb C^{(j+1)\times j}$ with $AW_j=W_{j+1}\bar H_j$, whose subdiagonal entries are real and positive before termination. Following Liesen \cite{Liesen2000}, consider the QR factorization
\begin{equation}\label{eq:qr}
\bar H_j=Q_j\mat{R_j\\0},\qquad Q_j=G_1\cdots G_j,
\end{equation}
with Givens factors
\[
G_k=\diag\Big(I_{k-1},\mat{c_k&-\bar s_k\\ s_k&c_k},I_{j-k}\Big),
\]
cf.\ \cite[(5.9)]{Liesen2000}, where $Q_j\in\mathbb C^{(j+1)\times(j+1)}$ is unitary, $R_j$ is upper triangular, $c_k\in[0,1)$ is a real nonnegative cosine and $s_k$, with $|s_k|=(1-c_k^2)^{1/2}>0$, a possibly complex sine.

Since $Q_j$ is unitary, its eigenvalues lie on the unit circle. We define $\varphi_j$ as the largest angular gap between consecutive eigenvalues of $Q_j$ in cyclic order. At full grade we write $\varphi=\varphi_{d-1}$, the gap parameter in \cite[Theorem~4.6]{Liesen2000}. Angular gaps are measured in radians, with lengths in $[0,2\pi]$.

\subsection{Two residual histories and their unitary representatives}\label{sec:twohist}
Matrices producing the same GMRES residual norms need not have the same spectrum. By a characterization of Duintjer Tebbens et al.\ \cite{DMSS2014}, a prescribed residual history fixes the moduli of the Schur parameters of a unitary Hessenberg representative but leaves their phases free. 
Although both of Liesen's bounds concern the residuals of the original GMRES problem, their unitary factors are associated with different residual histories. His RQ factor $\hat Q$ is associated with the original problem $(A,r_0)$ through his equivalence construction \cite[Theorem~3.2]{Liesen2000}, whereas the QR factor $Q_{d-1}$ is constructed from Arnoldi initialized with $Ar_0$ and corresponds to an auxiliary GMRES problem. The QR bound controls the original residuals through this auxiliary construction, with the additional conditioning factor $\kappa(R)$. This distinction matters because each residual history determines its own Schur-parameter moduli, which are held fixed while the free phases are varied to maximize the spectral gap. We first recall the general
characterization and then identify the residual
history encoded by Liesen's QR factor.

Consider a generic GMRES problem with $A\in\mathbb C^{N\times N}$ nonsingular, initial residual $b\ne0$ and initial guess $x_0=0$; we write $N$ and $b$ to distinguish it from the WZ--Arnoldi construction above. Assume that $b$ is cyclic for $A$, so that GMRES terminates at step $N$ and not earlier, and write $\rho_k=\|r_k\|_2$, $0\le k\le N$, so that $\rho_k>0$ for $k<N$. Following \cite{DMSS2014}, a pair $(U,g)$ with $U$ unitary and $g\ne0$ is \emph{GMRES $(A,b)$-equivalent} if GMRES applied to $(U,g)$ produces the same residual norms as GMRES applied to $(A,b)$, including the initial norm, so that $\|g\|_2=\|b\|_2$. A unitary upper Hessenberg matrix $Q_+$ of order $N$ with positive subdiagonal admits the Schur parametrization \cite{Gragg1993,DMSS2014}
\begin{gather}
Q_+=\mathcal G_1(\gamma_1)\cdots\mathcal G_{N-1}(\gamma_{N-1})\,\widetilde{\mathcal G}_N(\gamma_N),\label{eq:schurpar}\\
\mathcal G_k(\gamma)=\diag\Big(I_{k-1},\mat{-\gamma&\sigma\\ \sigma&\bar\gamma},I_{N-k-1}\Big),\qquad \widetilde{\mathcal G}_N(\gamma_N)=\diag(I_{N-1},-\gamma_N),\notag
\end{gather}
where $|\gamma_k|<1$ and $\sigma_k=(1-|\gamma_k|^2)^{1/2}>0$ for $1\le k<N$ ($\sigma$ in $\mathcal G_k$ denotes $\sigma_k$), and $|\gamma_N|=1$. The $\gamma_k$ are the Schur parameters and the $\sigma_k$ their complementary moduli.

\begin{lemma}[Unitary GMRES-equivalent matrices]\label{lem:dmss}
A pair $(U,g)$ with $U$ unitary is GMRES $(A,b)$-equivalent if and only if $\|g\|_2=\|b\|_2$ and the Arnoldi process for $(U,g)$ yields $UX=XQ_+$, $Xe_1=g/\|g\|_2$, with $X$ unitary and $Q_+$ of the form \eqref{eq:schurpar} with
\begin{equation}\label{eq:sigmares}
\sigma_k=\frac{\rho_k}{\rho_{k-1}},\qquad |\gamma_k|=\Big(1-\frac{\rho_k^2}{\rho_{k-1}^2}\Big)^{1/2},\qquad k=1,\dots,N-1 .
\end{equation}
The phases of the nonzero interior Schur parameters and the unimodular $\gamma_N$ are unrestricted by the residual norms.
\end{lemma}

\begin{proof}
The characterization follows from \cite[Theorem~7]{DMSS2014}; see also \cite[Theorem~5.26]{MeurantDuintjerTebbens2020}. For GMRES applied to $(Q_+,e_1)$, the residual norm after $k$ steps is $\prod_{\ell=1}^k\sigma_\ell$ \cite[(13)]{DMSS2014}. By unitary invariance and scaling, the corresponding residual norm for $(U,g)$ is $\|g\|_2\prod_{\ell=1}^k\sigma_\ell$. Thus equality of the prescribed residual histories is equivalent to $\|g\|_2=\rho_0$ and \eqref{eq:sigmares}. These conditions do not constrain the phases.
\end{proof}

Liesen's QR factor $Q_{d-1}$ is built from the starting vector $Ar_0$, so its Givens cosines are determined by the residual history of an auxiliary problem. The following identity, which follows from the residual-norm relation \cite[(13)]{DMSS2014} applied to the WZ--Arnoldi construction, makes this explicit.

\begin{lemma}[Liesen's cosines and the auxiliary residual history]\label{lem:aux}
Let $\tilde\rho_j=\min_{z\in\mathcal K_j(A,Ar_0)}\|Ar_0-Az\|_2$, $\tilde\rho_0=\|Ar_0\|_2$, be the residual norms of GMRES with initial residual $Ar_0$. For $1\le j\le d-1$, Liesen's cosines in \eqref{eq:qr} satisfy
\begin{equation}\label{eq:auxid}
c_j^2=1-\Big(\frac{\tilde\rho_j}{\tilde\rho_{j-1}}\Big)^2 .
\end{equation}
In particular, $c_j=0$ if and only if the auxiliary residual norm stagnates at step $j$.
\end{lemma}

\begin{proof}
The WZ--Arnoldi process starts from $w_1=Ar_0/\|Ar_0\|_2$ \cite{WalkerZhou1994}, so $\bar H_j$ is also the Arnoldi Hessenberg block of standard GMRES applied to the auxiliary problem. The Givens rotations that triangularize it have $|s_j|=\tilde\rho_j/\tilde\rho_{j-1}$ by the standard residual-norm identity; Liesen's rotations triangularize the same block and have the same magnitudes, although their phases may differ. Since $c_j\ge0$ and $c_j^2+|s_j|^2=1$, \eqref{eq:auxid} follows.
\end{proof}

Lemmas~\ref{lem:dmss} and~\ref{lem:aux} identify what the two residual histories determine: the moduli of the interior Schur parameters of their unitary Hessenberg representatives. For a prescribed history, these moduli are fixed, whereas the Schur phases and the terminal unimodular parameter remain free. Different choices can therefore produce different spectra and spectral gaps without changing the residual norms. Which phases maximize the largest gap is the optimality question; how the gap depends on moduli not yet observed is the information question. Both are analyzed through the paraorthogonal polynomials introduced next.

\subsection{Paraorthogonal polynomials and canonical representatives}\label{sec:popuc}
\paragraph{Role of paraorthogonal polynomials}
In the Gragg--GGT representation \cite{Gragg1986,Gragg1993}, the characteristic polynomial of a unitary upper Hessenberg matrix with positive subdiagonal is a paraorthogonal polynomial on the unit circle, whose Verblunsky coefficients are the matrix's Schur parameters up to convention-dependent signs and conjugation, and whose terminal unimodular parameter specifies the boundary condition. The advantage of this representation is that the zeros of paraorthogonal polynomials admit a scalar phase description: as developed in Section~\ref{sec:main}, angular gaps can then be studied through monotone phase functions rather than through direct comparisons of eigenvalues. We recall only the facts needed for this purpose.

Let $\T=\{z\in\mathbb C:|z|=1\}$. For monic OPUC we adopt Simon's Szeg\H{o} convention
\begin{equation}\label{eq:szego}
\Phi_{k+1}(z)=z\Phi_k(z)-\overline{\alpha_k}\Phi_k^*(z),\qquad \Phi_{k+1}^*(z)=\Phi_k^*(z)-\alpha_kz\Phi_k(z),\qquad\Phi_0=1,
\end{equation}
for $k=0,\dots,n-1$, where $\Phi_k^*(z)=z^k\overline{\Phi_k(1/\bar z)}$ is the reversed polynomial and $\alpha_k\in\mathbb C$, $|\alpha_k|<1$, are the Verblunsky coefficients. Given a boundary parameter $\beta\in\T$, the associated paraorthogonal polynomial is
\begin{equation}\label{eq:popuc}
P_{n+1}(z;\beta)=z\Phi_n(z)-\overline\beta\,\Phi_n^*(z).
\end{equation}
It has degree $n+1$, and its zeros are simple and lie on $\T$ \cite{SimonOPUC,Simanek2020}.

\begin{lemma}[Schur parameters and Verblunsky coefficients]\label{lem:ggt}
Let $Q_+$ be a unitary upper Hessenberg matrix of order $N$ with positive subdiagonal, in the parametrization \eqref{eq:schurpar}. Its characteristic polynomial is the paraorthogonal polynomial \eqref{eq:popuc} of degree $N$ with
\begin{equation}\label{eq:ggtmap}
\alpha_{k-1}=-\bar\gamma_k\quad(1\le k<N),\qquad \bar\beta=-\gamma_N .
\end{equation}
\end{lemma}

\begin{proof}
Since its subdiagonal is positive, $Q_+$ is the Arnoldi matrix of $(Q_+,e_1)$, so its leading block $H_k$ has characteristic polynomial $\Phi_k$, the monic OPUC of degree $k$ of the spectral measure of $(Q_+,e_1)$, for $k<N$. The factors after $\mathcal G_k$ in \eqref{eq:schurpar} act only on columns $k+1,\dots,N$, so $H_k=(\mathcal G_1\cdots\mathcal G_{k-1})[1{:}k,1{:}k]\,\diag(I_{k-1},-\gamma_k)$, and each $2\times2$ block has determinant $-1$. Hence $\det H_k=(-1)^k\gamma_k$ and $\Phi_k(0)=\gamma_k$, and since $\Phi_k(0)=-\overline{\alpha_{k-1}}$, $\alpha_{k-1}=-\bar\gamma_k$. For the full matrix, $\det Q_+=(-1)^N\gamma_N$, so the constant term of $\det(zI-Q_+)$ is $\gamma_N$, while that of $P_N(z;\beta)=z\Phi_{N-1}(z)-\bar\beta\,\Phi_{N-1}^*(z)$ is $-\bar\beta$; therefore $\bar\beta=-\gamma_N$.
\end{proof}

\begin{lemma}[Canonical polynomial for Liesen's factor]\label{lem:dictionary}
Let $1\le n\le d-1$, and let $Q_n$ be the unitary Hessenberg factor in \eqref{eq:qr}, with Givens cosines $c_1,\dots,c_n\in[0,1)$. Then
\begin{equation}\label{eq:prefpoly}
\det(zI+Q_n)=P_{n+1}^{\mathrm{can}}(z):=z\Phi_n(z)+\Phi_n^*(z),\qquad \alpha_{j-1}=-c_j\quad(1\le j\le n),
\end{equation}
where $\Phi_n$ is generated by \eqref{eq:szego}. Thus $P_{n+1}^{\mathrm{can}}$ is the paraorthogonal polynomial with boundary parameter $\beta=-1$, and $P_{n+1}^{\mathrm{can}}(1)=2\prod_{j=1}^n(1+c_j)>0$. Consequently $-1\notin\spec(Q_n)$, and the gap of $Q_n$ containing $-1$ corresponds, under $z\mapsto-z$, to the gap of $P_{n+1}^{\mathrm{can}}$ containing $z=1$.
\end{lemma}

\begin{proof}
We first remove the phases of the sines. Choosing $d_1=1$ and then $d_{k+1}$ successively so that the subdiagonal entry of $DQ_nD^*$ in position $(k+1,k)$ becomes positive, the diagonal unitary $D=\diag(d_1,\dots,d_{n+1})$ gives
\[
\widetilde Q_n=DQ_nD^*=\Omega_1\cdots\Omega_n,\qquad \Omega_j=\diag\Big(I_{j-1},\mat{c_j&-s_j\\ s_j&c_j},I_{n-j}\Big),
\]
with $s_j=(1-c_j^2)^{1/2}>0$, a unitary upper Hessenberg matrix with positive subdiagonal. For $1\le k\le n$, let $H_k$ be its leading $k\times k$ block and $\Theta_k(z)=\det(zI-H_k)$, with $\Theta_0=1$. By the classical Hessenberg--OPUC correspondence, these are the monic orthogonal polynomials of the spectral measure of $(\widetilde Q_n,e_1)$, with Verblunsky coefficients $a_{k-1}=-\overline{\Theta_k(0)}$. The factors after $\Omega_k$ act only on later columns, so $H_k=(\Omega_1\cdots\Omega_{k-1})[1{:}k,1{:}k]\,\diag(I_{k-1},c_k)$, and all rotation blocks have determinant one. Hence $\det H_k=c_k$, $\Theta_k(0)=(-1)^kc_k$ and $a_{k-1}=(-1)^{k+1}c_k$.

The characteristic polynomial of $\widetilde Q_n$ is $z\Theta_n(z)-\bar\eta\,\Theta_n^*(z)$ for some $\eta\in\T$; since $\det\widetilde Q_n=1$, comparison of constant terms gives $\eta=(-1)^n$. The rotated polynomials $\Phi_k(z)=(-1)^k\Theta_k(-z)$ satisfy $\Phi_k^*(z)=\Theta_k^*(-z)$ and the Szeg\H{o} recurrence with $\alpha_{k-1}=(-1)^ka_{k-1}=-c_k$, and the boundary parameter becomes $\beta=(-1)^{n+1}\eta=-1$. Therefore $P_{n+1}^{\mathrm{can}}(z)=z\Phi_n(z)+\Phi_n^*(z)=\det(zI+\widetilde Q_n)=\det(zI+Q_n)$, the last equality by diagonal similarity. Finally, the coefficients are real, so $\Phi_k(1)=\Phi_k^*(1)$ and \eqref{eq:szego} gives $\Phi_k(1)=(1+c_k)\Phi_{k-1}(1)$; hence $P_{n+1}^{\mathrm{can}}(1)=2\Phi_n(1)=2\prod_{k=1}^n(1+c_k)>0$. The correspondence of gaps follows from the rotation $z\mapsto-z$.
\end{proof}

We denote by $\psi_n$ the length of the gap of $Q_n$ containing $-1$, which is well defined by Lemma~\ref{lem:dictionary}.

We single out the representative $Q_{++}$ with
\[
\gamma_k=\Big(1-\frac{\rho_k^2}{\rho_{k-1}^2}\Big)^{1/2}\ge0\quad(1\le k<N),\qquad\gamma_N=1 .
\]
By \eqref{eq:ggtmap} its interior Verblunsky coefficients are $\alpha_{k-1}=-\gamma_k$ and its boundary parameter is $\beta=-1$, so its characteristic polynomial has exactly the canonical form \eqref{eq:prefpoly}, of degree $N$. This canonical representative will be shown to maximize the largest spectral gap among unitary matrices reproducing the prescribed GMRES residual history (Corollary~\ref{cor:observed}).

\begin{remark}[Knizhnerman's representative]\label{rem:knizhnerman}
$Q_{++}$ agrees, up to indexing and normalization, with the matrix $U_m$ of \cite[(6.1)]{Knizhnerman2000}; see also \cite{DMSS2014}. Our interest is in its spectral gaps.
\end{remark}

\begin{remark}[Original and auxiliary residual histories]\label{rem:twoclasses}
The two GMRES problems in Liesen's analysis both admit unitary GMRES-equivalent representatives, but their Schur moduli are determined by different residual histories:
\[
\begin{array}{@{}lll@{}}
\text{GMRES problem}&\text{Liesen's factor}&\text{Canonical representative}\\[2pt]
(A,r_0)\ \text{(original)}&\text{RQ factor }\hat Q&Q_{++}^{\mathrm{obs}}\\[3pt]
(A,Ar_0)\ \text{(auxiliary)}&\text{QR factor }Q_{d-1}&Q_{++}^{\mathrm{aux}}
\end{array}
\]
where $Q_{++}^{\mathrm{obs}}$ and $Q_{++}^{\mathrm{aux}}$ are the positive-Schur-parameter representatives of the respective histories. For the original problem, the Schur moduli are the observed residual ratios \eqref{eq:sigmares}; Liesen's RQ factor $\hat Q$ belongs to this class up to the diagonal unitary factors described in \cite[Proposition~2 and Corollary~4]{DMSS2014}, and its spectrum need not coincide with that of $Q_{++}^{\mathrm{obs}}$. For the auxiliary problem, Lemma~\ref{lem:aux} identifies the Schur moduli with Liesen's cosines, and by Lemmas~\ref{lem:dictionary} and~\ref{lem:ggt}, $\spec(-Q_{d-1})=\spec(Q_{++}^{\mathrm{aux}})$; the rotation $z\mapsto-z$ preserves all gap lengths. The two histories generally differ, although they may coincide for particular problems. Corollaries~\ref{cor:optimal} and~\ref{cor:observed} give the extremality statements for the two classes, and Section~\ref{sec:rqopt} examines when Liesen's RQ factor itself attains the optimum.
\end{remark}

\begin{remark}[Phase freedom and invariant Schur moduli]\label{rem:complexdictionary}
For the extremality analysis we must distinguish the moduli of the Schur parameters from their phases. Let $D_0$ be diagonal unitary. Right multiplication $Q_n\mapsto Q_nD_0$ preserves the magnitudes of the subdiagonal entries and the moduli of the interior Schur/Verblunsky coefficients: the leading $k\times k$ block of $Q_nD_0$ is that of $Q_n$ times a diagonal unitary matrix, so the modulus of its determinant, which the Gragg--GGT correspondence identifies with that of the interior coefficient after the positive-subdiagonal normalization, is unchanged. Right multiplication is not, in general, a similarity: the coefficient phases and the eigenvalues may change while the interior moduli stay fixed. This distinction is used in Corollary~\ref{cor:optimal}.
\end{remark}

\paragraph{A degree-two illustration of phase dependence}
The phase freedom discussed in
Remark~\ref{rem:complexdictionary} affects spectral gaps
already in the simplest nontrivial case.
For $n=1$ and $c_1=c\in[0,1)$, the canonical
polynomial \eqref{eq:prefpoly} is
$P_2^{\mathrm{can}}(z)=z^2+2cz+1$, with zeros
$e^{\pm i(\pi-\arccos c)}$. The gap containing
$z=1$ has length $2(\pi-\arccos c)$, whereas
the other gap has length $2\arccos c$.
For $c>0$, the former is strictly larger
and increases with $c$.
Now keep the interior coefficient $\alpha_0=-c$
fixed but change the boundary parameter from
$\beta=-1$ to $\beta=1$. The resulting polynomial
is $P_2(z;1)=z^2-1$, whose two gaps both have
length $\pi$. Thus, the same interior coefficient
can produce different largest spectral gaps,
depending on the boundary phase. Theorems~\ref{thm:largest} and~\ref{thm:phase}
establish the corresponding general gap-location
and phase-extremality results.

\paragraph{Notation}
\begin{center}\footnotesize
\begin{tabular}{@{}>{\raggedright\arraybackslash}p{0.25\linewidth}>{\raggedright\arraybackslash}p{0.67\linewidth}@{}}\toprule
Symbol & Meaning\\\midrule
$d$ & Krylov grade in the WZ--Arnoldi construction\\
$N$ & Dimension of the generic GMRES problem in the equivalence characterization\\
$r_k$, $\rho_k$ & Residual vectors and norms of the generic GMRES problem; for the original history, $b=r_0$\\
$\tilde\rho_k$ & Residual norms of the auxiliary GMRES problem with initial residual $Ar_0$\\
$c_j$ & Nonnegative Givens cosines of Liesen's QR factor\\
$Q_j$, $R_j$ & Unitary and upper triangular factors in \eqref{eq:qr}\\
$\hat Q$ & Liesen's RQ factor, associated with the original residual history\\
$\gamma_k$, $\sigma_k$ & Schur parameters and complementary moduli in \eqref{eq:schurpar}\\
$\alpha_k$, $\beta$ & Verblunsky coefficients and boundary parameter of a paraorthogonal polynomial\\
$Q_{++}$ & Positive-Schur-parameter representative (observed or auxiliary instance)\\
$\varphi_j$, $\varphi$, $\psi_j$ & Largest gaps of $Q_j$ and of $Q_{d-1}$; gap of $Q_j$ containing $-1$\\\bottomrule
\end{tabular}
\end{center}

\section{Pr\"ufer phases and the largest spectral gap}\label{sec:main}
Section~\ref{sec:setup} identifies the canonical paraorthogonal polynomial associated with Liesen's unitary QR factor. To address the optimality question posed in the Introduction, we proceed in two stages. In this section, we identify a largest spectral gap of the canonical configuration. In Sections~\ref{sec:optimal} and~\ref{sec:rqopt}, we determine whether other admissible choices of coefficient phases can produce a larger gap and derive the consequences for Liesen's QR and RQ bounds.

Rather than comparing the polynomial zeros directly, we describe them as level crossings of an increasing Pr\"ufer phase. This representation, standard in the theory of paraorthogonal polynomials \cite{Simanek2020}, allows us to compare spectral gaps through the growth of a scalar phase function. The key point is that the canonical coefficients align the slow regions of the elementary phase maps at zero, allowing the centered-interval comparison to propagate through the phase recursion.

For the canonical Verblunsky coefficients $\alpha_{j-1}=-c_j$, define
\[
B_k(z)=\frac{z\Phi_k(z)}{\Phi_k^*(z)},\qquad k\ge0 .
\]
Since the zeros of $\Phi_k$ lie in the open unit disk, $B_k$ is a finite Blaschke product, and $B_k(1)=1$. We therefore choose its continuous, strictly increasing boundary phase lift $F_k$ by
\[
B_k(e^{i\theta})=e^{iF_k(\theta)},\qquad F_k(0)=0 .
\]
The zeros of $P_{k+1}^{\mathrm{can}}=z\Phi_k+\Phi_k^*$ are precisely the points where $F_k(\theta)\equiv\pi\pmod{2\pi}$. Thus consecutive zeros correspond to consecutive phase levels separated by $2\pi$, and comparing spectral gaps amounts to comparing phase increments over arcs of prescribed length.

For $0\le c<1$, define the strictly increasing lift $h_c:\mathbb R\to\mathbb R$ by
\begin{equation}\label{eq:h}
e^{ih_c(u)}=\frac{e^{iu}+c}{1+ce^{iu}},\qquad h_c(0)=0 .
\end{equation}
It satisfies
\begin{equation}\label{eq:hprime}
\begin{gathered}
h_c(-u)=-h_c(u),\qquad h_c(u+2\pi)=h_c(u)+2\pi,\qquad h_c(\pi)=\pi,\\
h_c'(u)=\frac{1-c^2}{1+2c\cos u+c^2}>0 .
\end{gathered}
\end{equation}
For arbitrary Verblunsky coefficients, dividing the Szeg\H{o} recurrence \eqref{eq:szego} by $\Phi_{k-1}^*$, which has no zeros in the closed unit disk, shows that the Blaschke products $z\Phi_k/\Phi_k^*$ satisfy
\[
\frac{z\Phi_k(z)}{\Phi_k^*(z)}=z\,\frac{b(z)-\overline{\alpha_{k-1}}}{1-\alpha_{k-1}b(z)},\qquad b(z)=\frac{z\Phi_{k-1}(z)}{\Phi_{k-1}^*(z)},\qquad k\ge1 .
\]
For $\alpha_{k-1}=-c_k$ and $z=e^{i\theta}$, we have $b(e^{i\theta})=e^{iF_{k-1}(\theta)}$, and the quotient is the map in \eqref{eq:h} evaluated at $u=F_{k-1}(\theta)$. Since $h_c(0)=0$, the normalization $F_k(0)=0$ is preserved, and we obtain the phase recursion
\begin{equation}\label{eq:F}
F_0(\theta)=\theta,\qquad F_k(\theta)=\theta+h_{c_k}(F_{k-1}(\theta)) .
\end{equation}
In particular, every $F_k$ is odd and strictly increasing.

The derivative $h_c'$ is even and $2\pi$-periodic, and for $c>0$ it increases strictly with the circular distance from $2\pi\mathbb Z$ on $[0,\pi]$. Hence an interval centered at a multiple of $2\pi$ accumulates the least phase among intervals of the same length, provided that length is less than $2\pi$. The following lemma also covers intervals of length at least $2\pi$, using the periodic lift property.

\begin{lemma}[Centered-interval comparison]\label{lem:center}
For $0\le c<1$, $0\le a\le\pi$, $v-u\ge2a$, and any $\tau\in\mathbb R$,
\begin{equation}\label{eq:center}
h_c(v+\tau)-h_c(u+\tau)\ge2h_c(a).
\end{equation}
If $c>0$ and $0<v-u<2\pi$, the minimum among translated intervals of this fixed length is attained only when the translated interval is centered at a multiple of $2\pi$.
\end{lemma}

\begin{proof}
Set $L=v-u$. If $L=0$, then $a=0$ and the inequality is immediate. If $L\ge2\pi$, the lift property gives $h_c(v+\tau)-h_c(u+\tau)\ge2\pi\ge2h_c(a)$. It remains to consider $0<L<2\pi$. Define
\[
g(s)=\int_s^{s+L}h_c'(z)\,dz .
\]
By the symmetry and radial monotonicity of $h_c'$,
\[
g'(s)=h_c'(s+L)-h_c'(s)\ge0,\qquad -\frac L2\le s\le\pi-\frac L2 ;
\]
indeed, for an interval centered at $m=s+L/2\in[0,\pi]$, the right endpoint lies at least as far from $2\pi\mathbb Z$ as the left one. Reflection and periodicity then show that $g$ attains its minimum when the interval is centered at a multiple of $2\pi$. Consequently,
\[
h_c(v+\tau)-h_c(u+\tau)\ge2h_c(L/2)\ge2h_c(a).
\]
For $c>0$ the relevant monotonicity is strict away from the endpoints, which gives the stated uniqueness of the minimizer.
\end{proof}

For each $k\ge0$, let $t_k$ be the unique solution of
\[
F_k(t_k)=\pi,\qquad t_k\in(0,\pi] .
\]
Indeed, $F_k(0)=0$ and $F_k(\pi)=(k+1)\pi$, so $t_0=\pi$ and $0<t_k<\pi$ for $k\ge1$. By oddness, the zeros nearest to $z=1$ occur at angles $\pm t_k$, and the corresponding gap has length $2t_k$. We call $z=1$ the distinguished point of the canonical polynomial and the gap containing it the distinguished gap. By Lemma~\ref{lem:dictionary}, this gap corresponds, under the rotation $z\mapsto-z$, to the gap of Liesen's unitary factor $Q_k$ containing $-1$. To prove that this is a largest gap, we propagate the centered-interval comparison through the phase recurrence. The resulting inequality shows that no other zero-free arc can be longer than the distinguished gap.

\begin{theorem}[A largest gap at the distinguished point]\label{thm:largest}
For arbitrary $0\le c_1,\dots,c_n<1$, the gap containing $z=1$ among the zeros of the canonical polynomial \eqref{eq:prefpoly} is a largest gap and has length $2t_n$. Equivalently,
\begin{equation}\label{eq:gapmain}
\varphi_n=\psi_n=2t_n .
\end{equation}
If $c_1>0$, the distinguished gap is the unique largest gap.
\end{theorem}

\begin{proof}
We first establish the centered phase-increment inequality
\begin{equation}\label{eq:induction}
F_k(x+t)-F_k(x-t)\ge2F_k(t)
\end{equation}
for every $x\in\mathbb R$ and every $t\ge0$ with $F_k(t)\le\pi$, by induction on $k$. For $k=0$ it is an equality. Suppose it holds at level $k-1$, and let $F_k(t)\le\pi$. Since $F_k(t)=t+h_{c_k}(F_{k-1}(t))$ and $h_{c_k}$ is increasing with $h_{c_k}(\pi)=\pi$, we have $a:=F_{k-1}(t)\in[0,\pi]$, so the induction hypothesis applies at level $k-1$. With $u=F_{k-1}(x-t)$ and $v=F_{k-1}(x+t)$, the hypothesis gives $v-u\ge2a$, and Lemma~\ref{lem:center} yields $h_{c_k}(v)-h_{c_k}(u)\ge2h_{c_k}(a)$. Adding $2t$ and using \eqref{eq:F} proves \eqref{eq:induction} at level $k$.

Now take $t=t_n$. Since $F_n$ is odd and strictly increasing, $(-t_n,t_n)$ is the zero-free gap containing $z=1$, with phase increment exactly $2\pi$. By \eqref{eq:induction}, every interval of length $2t_n$ accumulates at least $2\pi$ of phase. A zero-free gap longer than $2t_n$ would contain an interval of that length with phase increment strictly less than $2\pi$, which is impossible. Hence the distinguished gap is a largest gap.

For uniqueness, suppose $c_1>0$ and put $t=t_n\in(0,\pi)$. Then $F_j(t_n)<\pi$ for all $j<n$: if $F_j(t_n)\ge\pi$ for some $j<n$, then $F_{j+1}(t_n)=t_n+h_{c_{j+1}}(F_j(t_n))\ge t_n+\pi>\pi$, and the same argument propagates to $F_n(t_n)$, a contradiction. At the first step, the strict part of Lemma~\ref{lem:center} gives $F_1(x+t)-F_1(x-t)>2F_1(t)$ whenever $x\not\equiv0\pmod{2\pi}$. This strict inequality propagates through the remaining steps. Indeed, suppose $v-u=F_{k-1}(x+t)-F_{k-1}(x-t)>2a$ with $a=F_{k-1}(t)<\pi$. If $v-u<2\pi$, the centered-interval comparison and the strict monotonicity of $h_{c_k}$ give $h_{c_k}(v)-h_{c_k}(u)\ge2h_{c_k}((v-u)/2)>2h_{c_k}(a)$; if $v-u\ge2\pi$, then $h_{c_k}(v)-h_{c_k}(u)\ge2\pi>2h_{c_k}(a)$. Adding $2t$ preserves strictness. Consequently $F_n(x+t_n)-F_n(x-t_n)>2\pi$ for every $x\not\equiv0\pmod{2\pi}$, so no other gap can have length $2t_n$.
\end{proof}

The condition $c_1>0$ is sufficient for uniqueness, but our assumptions also allow $c_1=0$, which by Lemma~\ref{lem:aux} means that the auxiliary GMRES iteration stagnates at its first step. For example, $c=(0,1/2,0)$ gives $P_4^{\mathrm{can}}(z)=z^4+z^2+1$, which has two largest gaps of length $2\pi/3$, centered at $z=1$ and $z=-1$.

The phase recurrence also reveals how the canonical largest gap changes as the Arnoldi factorization is extended. This observation provides the first connection with the information-limit question: it establishes a one-sided bound on the final spectral gap, without yet determining the accuracy of that bound.

\begin{corollary}[Strict decrease of largest prefix gaps]\label{cor:decreasing}
For every unreduced extension of the WZ--Arnoldi factorization, $\varphi_{n+1}<\varphi_n$. Consequently, the final largest gap satisfies $\varphi\le\varphi_n$ at every observed step, with strict inequality whenever further unreduced steps remain.
\end{corollary}

\begin{proof}
By \eqref{eq:F} and $F_n(t_n)=\pi$, $F_{n+1}(t_n)=t_n+h_{c_{n+1}}(\pi)=t_n+\pi>\pi$. Since $F_{n+1}$ is strictly increasing and $F_{n+1}(t_{n+1})=\pi$, it follows that $t_{n+1}<t_n$. The conclusion follows from Theorem~\ref{thm:largest}.
\end{proof}

We have established that the distinguished gap is a largest spectral gap of every canonical configuration, in particular of Liesen's QR factor, and that the corresponding prefix gaps strictly decrease as the Arnoldi factorization is extended. These results identify the relevant gap and provide an upper bound on its final value, but they do not yet establish optimality among different normalizations or quantify the remaining uncertainty. Sections~\ref{sec:optimal} and~\ref{sec:rqopt} address the optimality question by comparing admissible phase configurations and deriving the consequences for the QR and RQ bounds. The accuracy of incomplete gap information is investigated in Sections~\ref{sec:completion} and~\ref{sec:realize}.

\section{Extremal spectral gaps and QR optimality}
\label{sec:optimal}

Theorem~\ref{thm:largest} establishes that the distinguished gap is a largest spectral gap for the canonical coefficients
$\alpha_{j-1}=-c_j$, $\beta=-1$. We now ask
whether a different choice of coefficient phases
or boundary parameter can produce a larger gap
while preserving the interior coefficient moduli.

This question is relevant to GMRES because
prescribed residual ratios determine the moduli
of the Schur parameters but leave their phases
free (Lemma~\ref{lem:dmss}). We first establish
the extremal property of the canonical polynomial
and derive its consequences for unitary
GMRES-equivalent matrices and Liesen's QR factor.
Section~\ref{sec:rqopt} then applies these
results to Liesen's RQ factor.

The degree-two illustration in
Section~\ref{sec:setup} shows that changing
the boundary phase can alter the largest gap
even when the interior coefficient is fixed.
The following theorem establishes that the
canonical configuration maximizes the largest
gap in every degree. Its proof uses the
centered-interval comparison of
Lemma~\ref{lem:center}, which remains valid
when the elementary phase maps are shifted.

\begin{theorem}[Extremality of the real-negative phases]
	\label{thm:phase}
	Fix $0\le c_1,\ldots,c_n<1$. Among all
	degree-$n+1$ paraorthogonal polynomials
	\eqref{eq:popuc} with
	$|\alpha_{j-1}|=c_j$ and arbitrary
	$\beta\in\T$, the maximal largest zero gap
	equals $2t_n$, attained by the canonical
	choice $\alpha_{j-1}=-c_j$, $\beta=-1$.
	More precisely,
	\begin{equation}\label{eq:extremality}
		\gap(Z(P_{n+1}(\cdot;\beta)))\le2t_n,
	\end{equation}
	where $Z(P)$ denotes the zeros considered
	as circular arguments.
\end{theorem}

\begin{proof}
	Write
	$\alpha_{j-1}=-c_je^{i\tau_j}$.
	Let $\widetilde F_k$ be the continuous phase of
	the corresponding Blaschke product $z\Phi_k/\Phi_k^*$,
	with $\widetilde F_0(\theta)=\theta$. In the Blaschke
	recurrence preceding \eqref{eq:F}, now
	$-\overline{\alpha_{k-1}}=c_ke^{-i\tau_k}$ and
	$-\alpha_{k-1}=c_ke^{i\tau_k}$, so that, for
	$b=e^{iu}$,
	\[
	\frac{e^{iu}+c_ke^{-i\tau_k}}{1+c_ke^{i\tau_k}e^{iu}}
	=e^{-i\tau_k}\,\frac{e^{i(u+\tau_k)}+c_k}{1+c_ke^{i(u+\tau_k)}} .
	\]
	Hence $\widetilde F_k$ satisfies the following
	form of Simanek's recurrence
	\cite[Eq.~(4)]{Simanek2020}, which reduces to
	\eqref{eq:F} when all $\tau_k=0$:
	\begin{equation}\label{eq:G}
		\widetilde F_0(\theta)=\theta,\qquad
		\widetilde F_k(\theta)
		=\theta+h_{c_k}(\widetilde F_{k-1}(\theta)
		+\tau_k)-\tau_k.
	\end{equation}
	
	We compare its increments with those of
	the canonical phase $F_k$. We claim that,
	whenever $F_k(t)\le\pi$,
	\begin{equation}\label{eq:Gcompare}
		\widetilde F_k(x+t)-\widetilde F_k(x-t)
		\ge2F_k(t)
		\qquad(x\in\mathbb R).
	\end{equation}
	For $k=0$, this is an equality. Suppose
	the claim holds at level $k-1$.
	Since $F_k(t)\le\pi$, we have
	$a:=F_{k-1}(t)\in[0,\pi]$.
	Set
	$u=\widetilde F_{k-1}(x-t)$, $v=\widetilde F_{k-1}(x+t)$.
	By induction, $v-u\ge2a$.
	Applying Lemma~\ref{lem:center} with
	translation $\tau_k$ gives
	\[
	h_{c_k}(v+\tau_k)-h_{c_k}(u+\tau_k)
	\ge2h_{c_k}(a).
	\]
	Adding $2t$ and using \eqref{eq:G}
	proves \eqref{eq:Gcompare} at level $k$.
	
	Now take $t=t_n$, for which
	$F_n(t_n)=\pi$.
	By \eqref{eq:Gcompare}, every interval
	of length $2t_n$ accumulates at least
	$2\pi$ of phase under $\widetilde F_n$.
	The zeros of the paraorthogonal polynomial
	occur at the levels
	$\widetilde F_n(\theta)\equiv\argu\bar\beta\pmod{2\pi}$.
	Since $\widetilde F_n$ is strictly increasing,
	no zero-free gap can be longer than $2t_n$.
	The canonical polynomial attains a gap of
	this length by Theorem~\ref{thm:largest}.
\end{proof}

Theorem~\ref{thm:phase} has two consequences for GMRES, at different levels of generality. First, it shows that Liesen's nonnegative-cosine QR normalization maximizes the spectral gap among the diagonal-unitary normalizations of his Hessenberg factor, without changing the conditioning factor in the bound (Corollary~\ref{cor:optimal}). Second, for any prescribed GMRES residual history, it identifies the largest spectral gap attainable over all unitary GMRES-equivalent representations (Corollary~\ref{cor:observed}). This second result provides the reference optimum for studying Liesen's RQ factor, which is associated with the original residual history.

\begin{corollary}[Optimal QR normalization]
	\label{cor:optimal}
	Let $Q_n$ be Liesen's unitary Hessenberg
	factor with nonnegative Givens cosines.
	For every diagonal unitary matrix $D$ of
	order $n+1$,
	\begin{equation}\label{eq:optqr}
		\gap(\spec(Q_nD))
		\le \gap(\spec(Q_n)).
	\end{equation}
	Moreover, writing
	$D=\diag(D_{[n]},d_{n+1})$, where
	$D_{[n]}$ is diagonal unitary of order $n$,
	the transformation
	\[
	\bar H_n
	=(Q_nD)
	\begin{pmatrix}D_{[n]}^*R_n\\0\end{pmatrix}
	\]
	preserves $\kappa_2(R_n)$.
	Thus Liesen's nonnegative-cosine
	normalization maximizes the spectral gap
	among all full QR normalizations of
	$\bar H_n$, without changing the
	triangular-factor condition number.
\end{corollary}

\begin{proof}
	Right multiplication by $D$ preserves
	the magnitudes of the Hessenberg
	subdiagonal entries. After a diagonal
	unitary similarity restoring positive
	subdiagonal entries, the interior Schur
	parameters have the same moduli as those
	of $Q_n$. This follows from the
	Gragg--GGT correspondence
	\cite{Gragg1993,SimonOPUC}, or directly
	from the determinants of the leading
	principal blocks, as in
	Lemma~\ref{lem:dictionary}.
	
	Hence Theorem~\ref{thm:phase} bounds the
	largest gap of $Q_nD$ by $2t_n$.
	By Lemma~\ref{lem:dictionary} and
	Theorem~\ref{thm:largest},
	$\gap(\spec(Q_n))=2t_n$, proving
	\eqref{eq:optqr}.
	
	Since $D_{[n]}$ is unitary,
	$D_{[n]}^*R_n$ has the same singular
	values as $R_n$ and therefore the same
	condition number.
	
	Finally, $\bar H_n$ has full column rank
	because it is unreduced upper Hessenberg.
	Standard QR uniqueness shows that all
	its full QR factorizations, without
	column pivoting, differ by diagonal
	unitary factors of the stated form.
\end{proof}

\begin{remark}[Scope of QR optimality]
	The corollary establishes optimality
	of Liesen's normalization for the
	spectral-gap quantity entering his
	bound. It does not imply smaller
	GMRES residual norms or that the
	resulting bound is sharp for the
	given problem.
\end{remark}

We now pass from the normalizations of a fixed QR factorization to the broader class of all unitary matrices reproducing a prescribed GMRES residual history. By Lemma~\ref{lem:dmss}, every such matrix is unitarily similar to a positive-subdiagonal Hessenberg representative whose Schur-parameter moduli are fixed by the residual ratios. The remaining freedom in this representation lies in the phases, so Theorem~\ref{thm:phase} applies to the spectra of the whole class.

\begin{corollary}[Optimal gap over unitary GMRES-equivalent matrices]
	\label{cor:observed}
	Under the assumptions of
	Section~\ref{sec:twohist}, let
	$\mathcal U(A,b)$ denote the set of unitary
	matrices $U$ for which some initial vector
	$g$ makes $(U,g)$ GMRES $(A,b)$-equivalent.
	Define
	\[
	\chi_k=
	\left(1-\frac{\rho_k^2}{\rho_{k-1}^2}\right)^{1/2},
	\qquad 1\le k<N,
	\]
	and let $t^*=t_{N-1}$ be obtained from
	the canonical phase recurrence \eqref{eq:F}
	with $c_k=\chi_k$. Then:
	\begin{enumerate}[label=\textup{(\roman*)},leftmargin=2em]
		\item
		$\displaystyle
		\max_{U\in\mathcal U(A,b)}
		\gap(\spec U)=2t^*$.
		In particular, the optimal gap is determined
		by the residual ratios alone;
		
		\item
		the maximum is attained by the
		positive-Schur-parameter representative
		$Q_{++}$, whose largest gap is centered at $1$;
		
		\item
		if $\rho_1<\rho_0$, this gap is the
		unique largest gap of $Q_{++}$;
		
		\item
		$2t^*$ is strictly decreasing in each
		residual ratio $\rho_k/\rho_{k-1}$
		when the other ratios are fixed.
	\end{enumerate}
\end{corollary}

\begin{proof}
	By Lemma~\ref{lem:dmss}, every matrix in
	$\mathcal U(A,b)$ is unitarily similar to
	a Hessenberg matrix $Q_+$ whose interior
	Schur parameters satisfy
	$|\gamma_k|=\chi_k$, with arbitrary phases
	and arbitrary $\gamma_N\in\T$.
	Conversely, every such $Q_+$ reproduces
	the prescribed residual norms with a
	suitably scaled initial vector.
	
	By \eqref{eq:ggtmap}, the corresponding
	spectra are precisely the zero sets of
	paraorthogonal polynomials with
	$|\alpha_{k-1}|=\chi_k$ and arbitrary
	boundary parameter. Theorem~\ref{thm:phase}
	therefore gives the upper bound $2t^*$,
	attained by $Q_{++}$.
	Theorem~\ref{thm:largest} places its
	largest gap at $1$ and establishes its
	uniqueness when $\chi_1>0$, equivalently
	when $\rho_1<\rho_0$. This proves
	(i)--(iii).
	
	For (iv), recall that $h_c(u)$ is strictly
	decreasing in $c$ for $0<u<\pi$.
	At the canonical half-gap $t^*$, all
	intermediate phases entering the recurrence
	lie in $(0,\pi)$. Thus increasing any
	coefficient modulus $\chi_k$, while
	keeping the others fixed, strictly
	decreases $F_{N-1}(t^*)$ and hence
	increases the solution of
	$F_{N-1}(t)=\pi$.
	Since $\chi_k$ is strictly decreasing
	in $\rho_k/\rho_{k-1}$, assertion (iv)
	follows.
\end{proof}

\begin{remark}[Interpretation and scope]
	\label{rem:observedscope}
	The corollary is structural rather than
	algorithmic. All matrices in
	$\mathcal U(A,b)$ reproduce the same
	GMRES residual norms; selecting the
	representative with the largest spectral
	gap does not accelerate convergence.
	Moreover, $2t^*$ is determined by the
	residual history and therefore contains
	no additional information beyond it.
	
	For $N\ge2$, the unitary spectral
	approximation bound underlying
	\cite[(4.11), Lemma~4.5]{Liesen2000}
	gives, for every $U\in\mathcal U(A,b)$,
	\[
	\frac{\rho_k}{\rho_0}
	\le
	\frac{4}{
		\sec(\gap(\spec U)/4)^k-1},
	\qquad 1\le k\le N.
	\]
	Hence $Q_{++}$ yields the strongest bound
	of this form within the equivalence class.
	Whether Liesen's positive-diagonal RQ
	factor itself attains this optimum is
	examined in Section~\ref{sec:rqopt}.
	
	Stagnation is allowed: if
	$\rho_k=\rho_{k-1}$, then $\chi_k=0$.
	The uniqueness assertion in (iii)
	need not hold when $\chi_1=0$.
	Related spectral-separation estimates
	under uniform residual reduction were
	obtained by Knizhnerman
	\cite[Theorems~3.3 and~6.3]{Knizhnerman2000};
	these concern separation from $1$
	rather than largest-gap optimality over
	all admissible phases.
\end{remark}

We have established the largest spectral gap attainable for a prescribed GMRES residual history and shown that Liesen's QR normalization attains the corresponding optimum for its auxiliary history (Corollaries~\ref{cor:optimal} and~\ref{cor:observed}, Remark~\ref{rem:twoclasses}). For the original history, Corollary~\ref{cor:observed} identifies the optimal gap but does not yet establish whether Liesen's RQ factor attains it. The next section addresses this remaining part of the optimality question.

\section{Optimal normalization of Liesen's RQ factor}
\label{sec:rqopt}

We now complete the answer to the first research question by considering Liesen's RQ construction for the original GMRES residual history. The remaining task is to determine whether the optimal gap identified in Corollary~\ref{cor:observed} can be attained through an admissible normalization of the RQ factor, and when Liesen's positive-diagonal choice itself attains that optimum. Section~\ref{sec:rqconstruct} constructs an optimal normalization, while Section~\ref{sec:rqliesen} characterizes Liesen's choice and quantifies the possible loss when it is not optimal.

\subsection{Constructing an optimal RQ normalization}
\label{sec:rqconstruct}

Under the assumptions of
Section~\ref{sec:twohist}, let
$w_1,\ldots,w_N$ be the orthonormal
Walker--Zhou basis, satisfying
$\Span\{w_1,\ldots,w_j\}=A\mathcal K_j(A,b)$, $1\le j\le N$.
Set $W=[w_1,\ldots,w_N]$ and
$\eta_j=w_j^*b$, so that $\eta_N\ne0$.
Liesen \cite[(3.4)]{Liesen2000} introduces
the matrix
\[
\hat H=
\Bigl[
e_2,\ldots,e_N,\
\eta_N^{-1}
(1,-\eta_1,\ldots,-\eta_{N-1})^T
\Bigr].
\]
For an RQ factorization
$\hat H=\hat R\hat Q$, the unitary
matrix $W\hat QW^*$ is
GMRES-equivalent to $(A,b)$
\cite[Theorem~3.2]{Liesen2000}.
Liesen's bound \cite[(4.18)]{Liesen2000} uses the largest
spectral gap $\hat\varphi$ of $\hat Q$ when
$\hat R$ has positive diagonal.

The residual norms are directly related
to the coefficients $\eta_j$. Indeed,
the GMRES residual is
\[
r_{j-1}
=\sum_{\ell=j}^N\eta_\ell w_\ell,
\]
so that, writing
\[
S_j:=\sum_{\ell=j}^N|\eta_\ell|^2,
\qquad 1\le j\le N,
\]
we have $S_j=\rho_{j-1}^2$.
The following lemma identifies the
Schur parameters of Liesen's
positive-diagonal RQ factor explicitly.

\begin{lemma}[Schur parameters of Liesen's RQ factor]\label{lem:rqmoduli}
If $\hat R$ has positive diagonal, then $\hat R_{ii}^2=S_{i-1}/S_i$ for $2\le i\le N$, $\hat R_{11}=\|b\|^{-1}$, and $\hat Q$ is upper Hessenberg with $\hat Q_{j+1,j}=\rho_j/\rho_{j-1}>0$ for $1\le j\le N-1$. Hence the interior Schur parameters of $\hat Q$ satisfy $|\gamma_j|=\chi_j$, with $\chi_j$ as in Corollary~\ref{cor:observed}; more precisely,
\begin{equation}\label{eq:rqgamma}
\gamma_j(\hat Q)=-\frac{\overline{\eta_j}}{\sqrt{S_j}},\qquad 1\le j\le N .
\end{equation}
\end{lemma}
\begin{proof}
$\hat H\hat H^*=\diag(0,1,\dots,1)+vv^*$ with $v=\eta_N^{-1}(1,-\eta_1,\dots,-\eta_{N-1})^T$. Since $\hat R$ is upper triangular, the trailing principal submatrix of $\hat R\hat R^*=\hat H\hat H^*$ on indices $i,\dots,N$ equals $\hat R_{i:N,i:N}\hat R_{i:N,i:N}^*$, with determinant $\prod_{\ell\ge i}\hat R_{\ell\ell}^2$. For $i\ge2$ the same submatrix of $\hat H\hat H^*$ is $I+v_{i:N}v_{i:N}^*$, with determinant $1+\|v_{i:N}\|^2=S_{i-1}/|\eta_N|^2$. Quotients of consecutive minors give $\hat R_{ii}^2=S_{i-1}/S_i$, and $|\det\hat H|^2=|\eta_N|^{-2}$ gives $\hat R_{11}^2=1/S_1$. For $j<N$, $\hat Qe_j=\hat R^{-1}e_{j+1}$, whose entries below position $j+1$ vanish and whose $(j+1)$st entry is $1/\hat R_{j+1,j+1}=(S_{j+1}/S_j)^{1/2}=\rho_j/\rho_{j-1}$. For the phases, $\hat R\hat Q\eta=\hat H\eta=e_1$ and $\hat R_{11}=\|b\|^{-1}$ give $\hat Q\eta=\|b\|e_1$, so the first row of the unitary $\hat Q$ is $\overline{\eta}^{\,T}/\sqrt{S_1}$. In the form \eqref{eq:schurpar} the first row is $(\hat Q)_{1j}=-\sigma_1\cdots\sigma_{j-1}\gamma_j$, and $\sigma_1\cdots\sigma_{j-1}=(S_j/S_1)^{1/2}$ by the subdiagonal formula; comparing gives \eqref{eq:rqgamma}.
\end{proof}

\begin{lemma}[RQ freedom {\cite[Proposition~2]{DMSS2014}} and the phase law]\label{lem:rqphase}
Every RQ factorization of $\hat H$ is $\hat H=(\hat RD)(D^*\hat Q)$ with $D=\diag(d_1,\dots,d_N)$ diagonal unitary. With $s_1=1$, $s_{j+1}=s_jd_{j+1}$ and $S=\diag(s)$, the matrix $Q_D=S(D^*\hat Q)S^*$ is unitary upper Hessenberg with the same positive subdiagonal as $\hat Q$, $\spec Q_D=\spec(D^*\hat Q)$, and, in the parametrization \eqref{eq:schurpar},
\begin{equation}\label{eq:rqphaselaw}
\gamma_j(Q_D)=\overline{d_1\cdots d_j}\,\gamma_j(\hat Q),\qquad 1\le j\le N .
\end{equation}
\end{lemma}
\begin{proof}
If $\hat H=RQ$, then $\hat R^{-1}R=\hat QQ^*$ is upper triangular and unitary, hence diagonal unitary. The $(j+1,j)$ entry of $Q_D$ is $s_{j+1}\bar d_{j+1}\hat Q_{j+1,j}\bar s_j=\hat Q_{j+1,j}$. Finally $\det(Q_D)_{1:j,1:j}=|s_1\cdots s_j|^2\,\overline{d_1\cdots d_j}\,\det\hat Q_{1:j,1:j}$, and $\det(Q_+)_{1:j,1:j}=(-1)^j\gamma_j$ for every matrix of the form \eqref{eq:schurpar} (Lemma~\ref{lem:ggt}).
\end{proof}

The two preceding lemmas now allow us to
construct an optimal RQ normalization.
Indeed, the cumulative phases
$d_1\cdots d_j$ can be prescribed
successively, so the Schur parameters
can be brought to their canonical
nonnegative-real configuration.

\begin{proposition}[Optimal RQ normalization]
	\label{prop:rqopt}
	Let $t^*$ be defined as in
	Corollary~\ref{cor:observed}. Then
	\[
	\max_{D\ \mathrm{diagonal\ unitary}}
	\gap\bigl(\spec(D^*\hat Q)\bigr)
	=2t^*.
	\]
	An optimal normalization is obtained
	by prescribing the cumulative products
	$p_j=d_1\cdots d_j$ as
	\[
	p_j=
	\frac{\gamma_j(\hat Q)}
	{|\gamma_j(\hat Q)|},
	\qquad 1\le j<N,
	\quad \gamma_j(\hat Q)\ne0,
	\]
	choosing $p_j\in\T$ arbitrarily when
	$\gamma_j(\hat Q)=0$, and setting
	$p_N=\gamma_N(\hat Q)$.
	The diagonal entries are then given
	by $d_1=p_1$ and
	$d_j=p_j/p_{j-1}$ for $2\le j\le N$.
	
	The resulting unitary factor is similar
	to $Q_{++}^{\mathrm{obs}}$. Consequently,
	the largest gap attainable by normalizing
	Liesen's RQ factor equals the optimum
	over all unitary matrices reproducing
	the prescribed residual history.
\end{proposition}

\begin{proof}
	By Lemmas~\ref{lem:rqmoduli}
	and~\ref{lem:rqphase}, every normalized
	factor $Q_D$ has interior Schur moduli
	$|\gamma_j(Q_D)|=\chi_j$.
	Its spectrum therefore corresponds,
	by \eqref{eq:ggtmap}, to a
	paraorthogonal polynomial with
	interior coefficient moduli $\chi_j$.
	Theorem~\ref{thm:phase} gives
	$\gap(\spec(Q_D))\le2t^*$.
	
	With the stated cumulative phases,
	\eqref{eq:rqphaselaw} yields
	\[
	\gamma_j(Q_D)=\chi_j,
	\qquad 1\le j<N,
	\qquad
	\gamma_N(Q_D)=1.
	\]
	Thus $Q_D=Q_{++}^{\mathrm{obs}}$
	in the positive-subdiagonal Schur
	parametrization. By
	Corollary~\ref{cor:observed},
	this representative attains $2t^*$.
	Since $Q_D$ is unitarily similar
	to $D^*\hat Q$, the assertion follows.
\end{proof}

\subsection{Optimality of Liesen's choice and the resulting bound}
\label{sec:rqliesen}

The proposition gives one explicit
optimal normalization, but does not
characterize all maximizers.
To determine when Liesen's original
positive-diagonal normalization is
itself optimal, we need the equality
cases of the phase-extremality theorem.
The following result provides that
characterization when all interior
coefficient moduli are positive.

\begin{proposition}[Equality cases of Theorem~\ref{thm:phase}]
	\label{prop:equality}
	Fix $0<c_1,\ldots,c_n<1$, and let
	$t_n$ be the corresponding canonical
	half-gap. A degree-$n+1$
	paraorthogonal polynomial with
	$|\alpha_{j-1}|=c_j$ has a zero gap
	of length $2t_n$ if and only if
	there exists $x\in\mathbb R$ such that
	\[
	\alpha_{j-1}=-c_je^{-ijx},
	\qquad 1\le j\le n,
	\qquad
	\bar\beta=-e^{i(n+1)x}.
	\]
	The extremal gap is then centered
	at $e^{ix}$.
	
	Equivalently, a unitary Hessenberg
	matrix of order $N=n+1$ in the
	parametrization \eqref{eq:schurpar},
	with strictly positive interior
	Schur moduli $c_j$, attains the
	optimal gap if and only if
	\[
	\gamma_j=c_je^{ijx},
	\qquad 1\le j<N,
	\qquad
	\gamma_N=e^{iNx}
	\]
	for some $x\in\mathbb R$.
\end{proposition}

\begin{proof}
	Sufficiency follows from the rotation
	of the canonical configuration:
	the stated coefficients produce a
	zero set obtained by rotating the
	canonical zero set through the angle
	$x$ \cite{SimonOPUC}. Hence the
	largest gap has length $2t_n$.
	
	For necessity, write
	$\alpha_{j-1}=-c_je^{i\tau_j}$,
	and suppose that $(x-t,x+t)$,
	with $t=t_n$, is a zero-free arc
	of length $2t_n$ whose endpoints
	are zeros. Using the phase functions
	$\widetilde F_k$ from \eqref{eq:G},
	define
	\[
	D_k=\widetilde F_k(x+t)
	-\widetilde F_k(x-t),
	\qquad
	m_k=\frac{
		\widetilde F_k(x+t)+
		\widetilde F_k(x-t)}{2}.
	\]
	Since the endpoints are consecutive
	zeros, $D_n=2\pi=2F_n(t)$.
	
	First, $D_k<2\pi$ for every $k<n$.
	Indeed, if $D_j\ge2\pi$ for some
	$j<n$, the lift property and
	monotonicity of $h_{c_{j+1}}$ give
	$D_{j+1}\ge2t+2\pi>2\pi$,
	and the same argument propagates
	to $D_n$, a contradiction.
	
	The centered-interval comparison
	therefore gives, for $1\le k\le n$,
	\[
	D_k
	\ge2t+2h_{c_k}(D_{k-1}/2)
	\ge2t+2h_{c_k}(F_{k-1}(t))
	=2F_k(t).
	\]
	Since equality holds at $k=n$
	and every $h_{c_k}$ is strictly
	increasing, equality must hold
	at every preceding step:
	\[
	D_k=2F_k(t),\qquad 0\le k\le n.
	\]
	
	Moreover, $0<F_j(t)<\pi$ for $j<n$.
	Indeed, if $F_j(t)\ge\pi$ for some
	$j<n$, then
	$F_{j+1}(t)=t+h_{c_{j+1}}(F_j(t))\ge t+\pi>\pi$,
	and this inequality propagates to
	$F_n(t)$, contradicting
	$F_n(t)=\pi$.
	
	Because all $c_k>0$, the strict
	part of Lemma~\ref{lem:center}
	now implies that each translated
	interval at level $k-1$ is centered
	at a multiple of $2\pi$:
	\[
	m_{k-1}+\tau_k
	\equiv0\pmod{2\pi}.
	\]
	By oddness and the lift property
	of $h_{c_k}$, the phase recurrence
	then gives
	\[
	m_k\equiv x-\tau_k
	\equiv x+m_{k-1}\pmod{2\pi}.
	\]
	Since $m_0=x$, induction yields
	\[
	m_k\equiv(k+1)x\pmod{2\pi},
	\qquad
	\tau_k\equiv-kx\pmod{2\pi}.
	\]
	
	Finally, the endpoint condition
	$\widetilde F_n(x\pm t)
	\equiv\argu\bar\beta\pmod{2\pi}$
	gives
	\[
	\bar\beta=-e^{im_n}
	=-e^{i(n+1)x}.
	\]
	This proves the polynomial
	characterization. The matrix
	form follows from \eqref{eq:ggtmap}.
\end{proof}

We can now characterize exactly
when Liesen's positive-diagonal
RQ factor already realizes the
optimal gap. The condition is
expressed directly in terms of
the Walker--Zhou coefficients
$\eta_j$.

\begin{theorem}[When Liesen's RQ normalization is optimal]
	\label{thm:rqcriterion}
	Assume that there is no stagnation,
	equivalently $\eta_j\ne0$ for
	$1\le j\le N$.
	Then Liesen's positive-diagonal
	RQ factor attains the optimal gap,
	$\hat\varphi=2t^*$, if and only if
	there exists $x\in\mathbb R$ such that
	\[
	\eta_j=-|\eta_j|e^{-ijx},
	\qquad 1\le j\le N.
	\]
	
	For real $\eta$, this condition
	holds exactly for two sign patterns:
	either all $\eta_j<0$, or
	\[
	\operatorname{sgn}(\eta_j)
	=(-1)^{j+1},
	\qquad 1\le j\le N.
	\]
\end{theorem}

\begin{proof}
	By \eqref{eq:rqgamma},
	\[
	\gamma_j(\hat Q)
	=-\frac{\overline{\eta_j}}{\sqrt{S_j}},
	\qquad 1\le j\le N.
	\]
	Under the nonstagnation assumption,
	all interior Schur moduli are positive.
	Proposition~\ref{prop:equality}
	therefore shows that
	$\hat\varphi=2t^*$ if and only if
	there exists $x\in\mathbb R$ with
	\[
	-\frac{\overline{\eta_j}}{|\eta_j|}
	=e^{ijx},
	\qquad 1\le j\le N.
	\]
	This is equivalent to the stated
	condition on $\eta_j$.
	
	If $\eta$ is real, the condition
	for $j=1$ requires
	$e^{-ix}\in\{1,-1\}$.
	Thus $x\equiv0$ or $\pi$
	modulo $2\pi$, yielding exactly
	the two sign patterns.
\end{proof}

The optimal RQ normalization of
Proposition~\ref{prop:rqopt} yields a
corresponding improvement of Liesen's
spectral-gap convergence bound.

\begin{corollary}[Improved RQ bound]
	\label{cor:rqbound}
	Under the assumptions of
	Section~\ref{sec:twohist}, let
	$t^*$ be defined as in
	Corollary~\ref{cor:observed}. Then
	\[
	\frac{\rho_k}{\rho_0}
	\le
	\frac{4}{\sec(t^*/2)^k-1},
	\qquad 1\le k\le N.
	\]
	This bound is never weaker than
	Liesen's bound \cite[(4.18)]{Liesen2000}
	and is strictly stronger whenever
	$\hat\varphi<2t^*$.
	
	The quantity $t^*$ is obtained from
	the prescribed residual ratios through
	the scalar recurrence \eqref{eq:F};
	neither an RQ factorization nor a
	unitary eigenvalue computation is
	required.
\end{corollary}

\begin{proof}
	By Proposition~\ref{prop:rqopt}, there
	exists a diagonal unitary normalization
	of Liesen's RQ factor whose largest
	spectral gap is $2t^*$.
	This normalization is an admissible
	RQ factorization by
	Lemma~\ref{lem:rqphase}.
	Applying \cite[Theorem~4.6]{Liesen2000}
	to this factor gives the stated bound.
	
	Since $\hat\varphi\le2t^*$, the
	monotonic dependence of the right-hand
	side on the gap proves the comparison
	with Liesen's original bound.
\end{proof}

The following example shows that the
improvement can be arbitrarily large,
even when the original matrix is normal
and perfectly conditioned.

\begin{example}[An arbitrarily large loss in Liesen's RQ bound]
	\label{ex:rq2x2}
	For $0<\sigma<1$, set
	$c=(1-\sigma^2)^{1/2}$ and consider
	\[
	A_\sigma=
	\mat{c&\sigma\\ \sigma&-c},
	\qquad
	b_\sigma=\mat{c\\ \sigma}.
	\]
	The matrix $A_\sigma$ is real symmetric
	and orthogonal, with
	$\kappa_2(A_\sigma)=1$.
	
	Since $A_\sigma b_\sigma=e_1$ and
	$A_\sigma e_1=b_\sigma$, the
	Walker--Zhou basis is $W=I$ and
	$\eta=(c,\sigma)^T$.
	After one GMRES step,
	$\rho_1/\rho_0=\sigma$.
	
	Liesen's matrix and its RQ
	factorization satisfy
	\[
	\hat H=
	\mat{0&1/\sigma\\
		1&-c/\sigma},
	\qquad
	\hat H A_\sigma=
	\mat{1&-c/\sigma\\
		0&1/\sigma}.
	\]
	Thus the positive-diagonal RQ
	factor is $\hat Q=A_\sigma$.
	Its eigenvalues are $\pm1$, so
	$\hat\varphi=\pi$
	independently of $\sigma$.
	This agrees with
	Theorem~\ref{thm:rqcriterion},
	since both entries of $\eta$
	are positive.
	
	On the other hand, the optimal
	largest gap is
	\[
	2t^*
	=2(\pi-\arccos c)
	=2\pi-2\arcsin\sigma.
	\]
	At $k=1$, Liesen's original bound
	and the optimized bound of
	Corollary~\ref{cor:rqbound} are,
	respectively,
	\[
	B_{\mathrm L}(1)
	=\frac{4}{\sqrt2-1},
	\qquad
	B_*(1)=\frac{4s}{1-s},
	\quad
	s=\sin\left(\frac12\arcsin\sigma\right).
	\]
	Since $s\sim\sigma/2$ as
	$\sigma\to0$, we obtain
	\[
	\frac{B_{\mathrm L}(1)}
	{B_*(1)}
	\longrightarrow\infty,
	\qquad
	\frac{B_*(1)}{\rho_1/\rho_0}
	\longrightarrow2.
	\]
	
	Thus Liesen's positive-diagonal
	normalization can yield a bound
	arbitrarily worse than the optimal
	normalization, even for a perfectly
	conditioned normal matrix.
	In this family, the optimized bound
	remains asymptotically within a
	factor of two of the actual
	one-step residual ratio.
\end{example}

\begin{remark}[Scope of the RQ results]
	\label{rem:rqscope}
	The improvement concerns the
	spectral-gap bound, not the GMRES
	residuals themselves. Liesen's
	Theorem~4.6 remains valid for the
	original normalization; the
	optimized normalization gives a
	stronger instance of the same bound.
	Unlike a bound available during
	an incomplete GMRES run, the
	quantity $t^*$ used here depends
	on the complete residual history.
	
	The analysis also covers the RQ
	factor of $H=W^*AW$ at full grade.
	Indeed, Liesen's relation
	$H=\widetilde R\hat H$
	\cite[(3.5)]{Liesen2000}, with
	$\widetilde R$ nonsingular upper
	triangular, shows that the RQ
	factors of $H$ and $\hat H$
	belong to the same diagonal
	normalization family; see also
	\cite[Proposition~2]{DMSS2014}.
	
	The existence of an optimal RQ
	normalization follows from
	Corollary~\ref{cor:observed}
	and the established diagonal
	freedom. The additional results
	here are the explicit phase rule
	of Proposition~\ref{prop:rqopt},
	the equality characterization
	in Proposition~\ref{prop:equality},
	the criterion of
	Theorem~\ref{thm:rqcriterion},
	and the quantitative separation
	exhibited in
	Example~\ref{ex:rq2x2}.
\end{remark}

We have thus answered the first question posed in the Introduction, within the normalization classes considered here. Liesen's QR normalization already attains the largest gap among diagonal-unitary normalizations, none of which changes $\kappa(R)$ (Corollary~\ref{cor:optimal}). For the original GMRES residual history, an explicit RQ normalization attains the largest gap over all unitary representatives of that history and hence the strongest bound of Liesen's RQ form (Proposition~\ref{prop:rqopt}, Corollary~\ref{cor:rqbound}). In the absence of stagnation, Theorem~\ref{thm:rqcriterion} characterizes exactly when Liesen's original RQ choice attains this optimum, while Example~\ref{ex:rq2x2} shows that the difference can otherwise be arbitrarily large across problems. These conclusions concern the convergence bounds, not the actual GMRES residuals.

\section{Sharp spectral-gap ranges from cosine prefixes}
\label{sec:completion}

The preceding sections establish the optimality of the canonical spectral-gap configuration and its consequences for Liesen's QR and RQ bounds. We now turn to the second question posed in the Introduction: how accurately can the final spectral gap be determined from incomplete Arnoldi information?

The answer proceeds in two stages. In this section, Theorem~\ref{thm:completion} determines the exact range of final canonical spectral gaps compatible with the observed Givens cosines and a prescribed final Krylov grade. Unlike in Sections~\ref{sec:optimal} and~\ref{sec:rqopt}, the coefficient phases remain fixed at their canonical values; only the unseen cosines vary. By Lemma~\ref{lem:aux}, the observed cosines are determined by the residual ratios of the auxiliary GMRES problem, so the interval describes the possible final gaps across completions compatible with that partial history (Remark~\ref{rem:residualreading}). Strict monotonicity identifies the extremal completions, and continuity shows that every intermediate gap is attainable. In Section~\ref{sec:realize}, we prove that the interval remains sharp even when the entire observed Hessenberg prefix is fixed, while the matrix and initial residual are allowed to vary. Thus no narrower interval can be guaranteed from that prefix and the final grade alone.

For a canonical cosine sequence
$c=(c_1,\ldots,c_{d-1})$, write
$\varphi(c)=2t_{d-1}$, where
$F_{d-1}(t_{d-1})=\pi$.
Suppose that $c_1,\ldots,c_n$ are known,
with $0\le n\le d-1$, and let
$m=d-1-n$ denote the number of unseen cosines.

\begin{theorem}[Strict parameter monotonicity and sharp completion bounds]
	\label{thm:completion}
	Under the preceding assumptions:
	
	\begin{enumerate}[label=(\roman*),leftmargin=2em]
		\item
		The largest gap $\varphi(c)$ is strictly
		increasing in each cosine $c_j\in[0,1)$,
		with all other cosines fixed.
		
		\item
		Suppose that the unseen cosines vary
		freely in $[0,1)^m$.
		Let $t_{\min}$ be the unique solution of
		\begin{equation}\label{eq:lowerroot}
			F_n(t_{\min})+mt_{\min}=\pi.
		\end{equation}
		Then
		\begin{equation}\label{eq:sharpinterval}
			\boxed{\qquad
				2t_{\min}\le\varphi(c)\le
				\varphi_n=2t_n.
				\qquad}
		\end{equation}
		The lower bound is attained when every
		unseen cosine is zero.
		If $m>0$, the upper inequality is strict,
		and $2t_n$ is the supremum as all unseen
		cosines tend to $1$ from below.
		In fact, the exact attainable set is
		\[
		[2t_{\min},\,2t_n),\qquad m>0.
		\]
		If $m=0$, the final gap is already known
		and both bounds coincide.
		
		\item
		If the unseen cosines satisfy
		$0\le\ell_j\le c_j\le u_j<1$,
		then their all-lower and all-upper
		tails attain, respectively, the exact
		minimum and maximum of $\varphi(c)$.
	\end{enumerate}
\end{theorem}

\begin{proof}
	For $0<u<\pi$,
	\begin{equation}\label{eq:dh}
		\frac{\partial h_c(u)}{\partial c}
		=-\frac{2\sin u}
		{1+2c\cos u+c^2}<0.
	\end{equation}
	Let $t$ satisfy $F_{d-1}(t)=\pi$.
	All preceding phases satisfy
	$0<F_k(t)<\pi$ for $k<d-1$:
	otherwise the recurrence
	$F_{k+1}(t)=t+h_{c_{k+1}}(F_k(t))$
	would force $F_{d-1}(t)>\pi$.
	
	Differentiating \eqref{eq:F} with respect
	to $c_j$, the contribution at step $j$
	is strictly negative by \eqref{eq:dh}.
	At every subsequent step it is
	multiplied by a positive derivative
	$h_{c_k}'>0$. Hence
	\[
	\frac{\partial F_{d-1}(t)}
	{\partial c_j}<0.
	\]
	Since $F_{d-1}'(t)>0$, implicit
	differentiation of
	$F_{d-1}(t)=\pi$ gives
	$\partial t/\partial c_j>0$.
	At $c_j=0$ the same conclusion
	holds in the one-sided sense.
	This proves (i).
	
	For (ii), strict monotonicity shows
	that the minimum is attained by
	setting all unseen cosines to zero.
	Because $h_0(u)=u$, each such step
	adds $t$ to the phase recurrence.
	The equation for the final half-gap
	therefore reduces to
	\eqref{eq:lowerroot}.
	
	By Corollary~\ref{cor:decreasing},
	the largest gap decreases strictly
	under each additional unreduced step,
	so $\varphi(c)<2t_n$ when $m>0$.
	
	To show that this upper bound is sharp,
	let all unseen cosines approach $1$
	from below. For every fixed
	$0<t<t_n$, we have
	$0<F_n(t)<\pi$, and
	\[
	h_c(u)\longrightarrow0
	\quad\text{as }c\uparrow1,
	\qquad 0<u<\pi.
	\]
	Applying this limit successively
	through the unseen steps shows that
	the completed phase at $t$ tends to
	$t<\pi$. Hence its positive
	$\pi$-crossing approaches $t_n$,
	establishing the supremum.
	
	Finally, let all unseen cosines
	have a common value $s\in[0,1)$.
	By (i), the resulting gap is a
	continuous, strictly increasing
	function of $s$. It equals
	$2t_{\min}$ at $s=0$ and tends
	to $2t_n$ as $s\uparrow1$.
	Therefore every value in
	$[2t_{\min},2t_n)$ is attained.
	
	Part (iii) follows directly from
	strict monotonicity and continuity
	on the closed parameter box.
\end{proof}

\begin{remark}[Quantitative interpretation]
	\label{rem:weak}
	If no cosines have been observed,
	$F_0(t)=t$, and \eqref{eq:lowerroot}
	gives $2t_{\min}=2\pi/d$, the
	average spacing of $d$ points on
	the unit circle. Any positive
	observed cosine raises this
	lower bound strictly.
	
	The interval \eqref{eq:sharpinterval}
	quantifies the uncertainty remaining
	after observing the first $n$
	cosines, conditional on the final
	grade $d$. Its width need not be
	small, particularly when many
	cosines remain unseen.
	
	These bounds are exact for
	unrestricted cosine completions.
	Whether the extremal tails can
	be realized by matrices preserving
	a specified Arnoldi prefix is a
	separate question, addressed in
	Section~\ref{sec:realize}.
\end{remark}

\begin{remark}[Interpretation for GMRES residual histories]
	\label{rem:residualreading}
	Theorem~\ref{thm:completion} has a direct
	interpretation for GMRES residual histories.
	By Lemma~\ref{lem:dmss}, the residual ratios
	determine the Schur-parameter moduli of the
	corresponding canonical unitary representative
	through $|\gamma_j|=(1-\sigma_j^2)^{1/2}$.
	For Liesen's QR factor, these are
	the cosines determined by the
	auxiliary history in
	Lemma~\ref{lem:aux}.
	
	Thus a prescribed prefix of
	residual ratios, with $m>0$
	remaining steps, determines the
	exact interval
	$[2t_{\min},2t_n)$ of
	possible optimal spectral gaps
	over unrestricted nonterminating
	continuations. Its lower endpoint
	corresponds to stagnation at every
	remaining step, while its upper
	endpoint is approached as the
	unseen residual ratios tend to zero.
	
	The realization of arbitrary
	nonincreasing GMRES residual
	histories by suitable matrix-vector
	pairs is established in
	\cite{GreenbaumPtakStrakos1996};
	see also \cite[Theorem~3.5]{Knizhnerman2000}.
	For complete stagnation, the
	corresponding equally spaced
	unitary spectrum is characterized
	in \cite[Proposition~10]{DMSS2014}.
	
	These realizations concern
	compatible GMRES problems, not
	necessarily continuations of the
	same matrix or the same complete
	Arnoldi prefix. For a fixed matrix,
	the continuation is already
	determined.
\end{remark}

\section{Sharpness and comparison of prefix gap bounds}
\label{sec:realize}

Section~\ref{sec:completion} determines the exact
range of final canonical gaps compatible with a
prescribed cosine prefix. We now examine two
consequences for incomplete GMRES information.
First, we establish whether these bounds remain
sharp when the entire observed WZ--Arnoldi
Hessenberg prefix is fixed. We then compare
the canonical gap enclosure derived from residual
ratios with Liesen's truncated RQ construction.
These questions involve different information
constraints and are treated separately.

\subsection{Matrix realization of cosine completions}

Theorem~\ref{thm:completion} establishes sharpness
over arbitrary admissible cosine tails. However,
fixing the observed Hessenberg prefix
$\bar H_n$ imposes more information than fixing
its Givens cosines: the complex matrix entries
must also be preserved. It is therefore not
immediate that every admissible cosine tail
can arise from a matrix with this prescribed
prefix.

Realizing a prescribed cosine tail with a
prescribed prefix is an inverse problem, but of a
different kind from the classical inverse
eigenvalue problems for unitary Hessenberg
matrices, which reconstruct such a matrix from
prescribed spectral data
\cite{AGR1991,AmmarHe1995}: here the observed
prefix $\bar H_n$ and the future Givens cosines
are prescribed, the completed Hessenberg matrix
need not be unitary, and its spectrum is not
prescribed.

We consider unrestricted completions in which
$\bar H_n$ and the final Krylov grade $d$ are
fixed, while the remaining Hessenberg columns,
the matrix $A$, and the initial residual $r_0$
may vary. The following construction shows
that fixing the full prefix imposes no
additional restriction on the admissible
cosine tails.

\begin{lemma}[Inverse Hessenberg construction]
	\label{lem:realize}
	Let $0\le n\le d-1$, and let
	$\bar H_n\in\mathbb C^{(n+1)\times n}$
	be an unreduced upper Hessenberg Arnoldi
	prefix with positive subdiagonal
	(the prefix is empty when $n=0$).
	For any prescribed tail
	$c_{n+1},\ldots,c_{d-1}\in[0,1)$,
	there exist a nonsingular
	$A\in\mathbb C^{d\times d}$ and
	$r_0\ne0$ such that WZ--Arnoldi,
	started from $Ar_0$, reproduces
	exactly $\bar H_n$ and has the
	prescribed remaining Givens cosines.
\end{lemma}

\begin{proof}
	We construct a nonsingular upper
	Hessenberg matrix $H_d$ whose first
	$n$ columns agree with $\bar H_n$.
	
	Suppose the columns through $j-1$
	have been fixed, where
	$n+1\le j\le d-1$.
	Let $V_{j-1}$ be the accumulated
	unitary transformation on the leading
	$j$ coordinates determined by the
	preceding Givens rotations.
	Thus $V_{j-1}^*$ applies these
	rotations to the leading $j$ entries
	of column $j$.
	
	Choose $\omega_j>0$ and set
	\[
	\delta_j=c_j\omega_j,\qquad
	h_{j+1,j}=\sqrt{1-c_j^2}\,\omega_j>0.
	\]
	Choose the first $j$ entries
	of column $j$ to be
	\[
	H_d(1{:}j,j)=V_{j-1}\delta_je_j,
	\]
	and set all entries below
	position $j+1$ to zero.
	
	After applying the preceding
	rotations, the new column has
	projected diagonal entry
	$\delta_j$ and subdiagonal entry
	$h_{j+1,j}$. Consequently, its
	Givens cosine is
	\[
	\frac{\delta_j}
	{\sqrt{\delta_j^2+h_{j+1,j}^2}}
	=c_j.
	\]
	This construction preserves the
	previously fixed columns and
	produces the prescribed cosine.
	Repeating it for
	$j=n+1,\ldots,d-1$ completes
	the first $d-1$ columns.
	
	Since the subdiagonal entries
	are positive, these columns
	are linearly independent.
	Choose the final column outside
	their span, making $H_d$
	nonsingular.
	
	Finally, set
	\[
	A=H_d,\qquad r_0=A^{-1}e_1.
	\]
	Then $Ar_0=e_1$. Arnoldi applied
	to $A$ with starting vector $e_1$
	generates the coordinate basis
	$e_1,\ldots,e_d$, because $A$
	is unreduced upper Hessenberg
	with positive subdiagonal.
	It therefore reproduces the
	columns of $H_d$ exactly.
	
	In particular, the observed
	prefix $\bar H_n$ is preserved
	and the remaining Givens cosines
	have the prescribed values.
\end{proof}

\begin{corollary}[Exact gap interval for a fixed WZ--Arnoldi prefix]
	\label{cor:matrixinterval}
	Fix an unreduced Hessenberg prefix
	$\bar H_n$ and a target grade $d$,
	and let $m=d-1-n$. Among unrestricted
	nonsingular $d\times d$ matrices
	with a freely chosen initial residual
	that reproduce this prefix, the set
	of attainable final largest gaps is
	exactly
	\[
	[2t_{\min},\varphi_n)
	\qquad\text{if }m>0,
	\]
	where $t_{\min}$ is defined by
	\eqref{eq:lowerroot} and
	$\varphi_n=2t_n$.
	If $m=0$, the attainable set is
	the singleton $\{\varphi_n\}$.
\end{corollary}

\begin{proof}
	Every admissible matrix completion
	has a cosine tail in $[0,1)^m$.
	Conversely, Lemma~\ref{lem:realize}
	realizes every such tail while
	preserving the given Hessenberg
	prefix. The exact attainable set
	therefore follows from
	Theorem~\ref{thm:completion}.
\end{proof}

\begin{remark}[Information model and residual histories]
	\label{rem:history}
	The sharpness in
	Corollary~\ref{cor:matrixinterval}
	holds for a specific information
	model: the observed WZ--Arnoldi
	Hessenberg prefix and the final
	grade are fixed, while the matrix
	$A$ and the initial residual
	$r_0=A^{-1}e_1$ may vary with the
	completion.
	
	In particular, we do not claim
	that arbitrary cosine tails can
	be realized while keeping both
	the observed prefix and the
	original initial residual fixed.
	Classical freedom results for
	GMRES residual histories and
	Ritz values
	\cite{GreenbaumPtakStrakos1996,DuintjerTebbensMeurant2012}
	consider different prescribed-data
	constraints.
	
	Nor does the corollary imply
	sharpness within more restrictive
	classes, such as normal, positive
	definite, structured, or
	fixed-spectrum matrices.
\end{remark}

\begin{remark}[Minimax uncertainty from a fixed prefix]
	\label{rem:minimax}
	The exact interval also determines
	the best possible worst-case
	accuracy of estimating the final
	canonical gap from the observed
	prefix and the final grade alone.
	
	Indeed, any such estimate
	$\widetilde\varphi$ satisfies
	\[
	\sup_{\mathrm{compatible\ completions}}
	\bigl|
	\widetilde\varphi-\varphi_{\mathrm{final}}
	\bigr|
	\ge
	\frac{\varphi_n-2t_{\min}}{2}.
	\]
	The midpoint estimate
	\[
	\widetilde\varphi_{\mathrm{mid}}
	=\frac{\varphi_n+2t_{\min}}{2}
	\]
	attains this worst-case error,
	even when the upper endpoint is
	only approached.
	
	Thus the half-width of the
	completion interval is the exact
	minimax error for absolute
	gap estimation in the unrestricted
	prefix-only information model.
	This does not describe uncertainty
	in the continuation of a fixed
	matrix.
\end{remark}

\subsection{Comparison with Liesen's truncated RQ construction}

The preceding subsection establishes the
sharpness of the canonical gap bounds under
unrestricted matrix completions. We now turn
to a related question concerning partial
GMRES residual information.

In Section~\ref{sec:rqopt}, we determined
the optimal normalization of Liesen's full
RQ factor. During an incomplete run, however,
Liesen proposes a truncated RQ construction
to approximate the final spectral gap
\cite[\S5.3]{Liesen2000}.
We compare the largest gap attainable by
normalizing this truncated factor with the
canonical prefix gap obtained directly
from the observed residual ratios. Here the canonical prefix gap is formed from the residual ratios of the original GMRES problem, rather than from the auxiliary history associated with Liesen's QR factor. Both constructions are compared as upper enclosures of the final optimal gap for the original residual history.

When $\eta_n\ne0$, equivalently when GMRES
does not stagnate at step $n$, Liesen
constructs the matrix $\hat H_n$ from
$\eta_1,\ldots,\eta_n$ and computes
$\hat H_n=\hat R_n\hat Q_n$;
see \cite[(5.14)]{Liesen2000}.
Unlike the QR construction, this RQ
factorization does not admit the same
simple incremental update.
The first corollary identifies its
Schur-parameter moduli.

\begin{corollary}[Truncated Schur moduli]
	\label{cor:trunc}
	Let $2\le n\le N-1$, assume
	$\eta_n\ne0$, and let $\hat R_n$
	have positive diagonal.
	The interior Schur parameters of
	$\hat Q_n$ have moduli
	\[
	\chi_j^{(n)}
	=
	\left(
	\frac{\rho_{j-1}^2-\rho_j^2}
	{\rho_{j-1}^2-\rho_n^2}
	\right)^{1/2},
	\qquad 1\le j<n.
	\]
	Moreover,
	\[
	\max_{D\ \mathrm{diagonal\ unitary}}
	\gap\bigl(\spec(D^*\hat Q_n)\bigr)
	=
	2t_{n-1}
	\bigl(\chi_1^{(n)},\ldots,
	\chi_{n-1}^{(n)}\bigr),
	\]
	and the maximum is attained by
	the phase rule of
	Proposition~\ref{prop:rqopt}.
\end{corollary}

\begin{proof}
	The argument of
	Lemma~\ref{lem:rqmoduli}
	applies to $\hat H_n$ with
	\[
	S_j^{(n)}
	=\sum_{\ell=j}^n|\eta_\ell|^2
	=\rho_{j-1}^2-\rho_n^2.
	\]
	Since $\eta_n\ne0$, all these
	quantities are positive.
	The subdiagonal entries of
	$\hat Q_n$ are
	\[
	\left(\frac{S_{j+1}^{(n)}}
	{S_j^{(n)}}\right)^{1/2}>0,
	\]
	and its interior Schur parameters
	satisfy
	\[
	|\gamma_j(\hat Q_n)|^2
	=\frac{|\eta_j|^2}{S_j^{(n)}}
	=\frac{\rho_{j-1}^2-\rho_j^2}
	{\rho_{j-1}^2-\rho_n^2}.
	\]
	The optimality statement follows
	from Lemma~\ref{lem:rqphase}
	and Proposition~\ref{prop:rqopt},
	applied in dimension $n$.
\end{proof}

The truncated moduli can now be
compared with those of the original
residual history. This yields an
ordering of the corresponding
upper enclosures of the final
optimal gap.

\begin{corollary}[Ordering of the upper enclosures]
	\label{cor:order}
	Under the assumptions of
	Corollary~\ref{cor:trunc}, let
	$\chi_j$ denote the Schur moduli
	of the original residual history,
	as in Corollary~\ref{cor:observed}.
	Then
	\[
	\begin{aligned}
		2t^*
		&\le
		2t_n(\chi_1,\ldots,\chi_n)\\
		&<
		2t_{n-1}(\chi_1,\ldots,\chi_{n-1})\\
		&\le
		2t_{n-1}
		\bigl(\chi_1^{(n)},\ldots,
		\chi_{n-1}^{(n)}\bigr).
	\end{aligned}
	\]
	Consequently, even after optimal
	normalization, Liesen's truncated
	RQ construction provides no tighter
	upper enclosure of the final
	optimal gap than the canonical
	prefix gap computed from the
	available residual ratios.
\end{corollary}

\begin{proof}
	For $1\le j<n$, the definitions give
	\[
	\chi_j^2
	=
	\frac{\rho_{j-1}^2-\rho_j^2}
	{\rho_{j-1}^2},
	\qquad
	(\chi_j^{(n)})^2
	=
	\frac{\rho_{j-1}^2-\rho_j^2}
	{\rho_{j-1}^2-\rho_n^2}.
	\]
	Hence $\chi_j^{(n)}\ge\chi_j$.
	The last inequality follows from
	Theorem~\ref{thm:completion}(i).
	
	The middle inequality is
	Corollary~\ref{cor:decreasing},
	applied when the additional
	cosine $\chi_n$ is included.
	The first inequality follows
	from the same corollary by
	extending the canonical prefix
	to the complete sequence.
\end{proof}

The comparison concerns upper
enclosures of the final optimal
gap $2t^*$, not predictions of
Liesen's unoptimized gap
$\hat\varphi$. Nor does it provide
a certified online bound for
future GMRES residual norms.

Liesen also considers an
approximation based on the RQ
factorization of
$H_n=W_n^*AW_n$
\cite[\S5.3]{Liesen2000}.
For $n<N$, this is a different
construction and is not covered
by the present comparison.

We have thus answered the second question posed in the Introduction within the unrestricted prefix-only information model. The observed Hessenberg prefix and prescribed final grade determine an exact interval of possible final canonical gaps, and no narrower interval can be guaranteed from these data alone (Theorem~\ref{thm:completion}, Corollary~\ref{cor:matrixinterval}). The interval's half-width is the smallest possible worst-case absolute error of any estimate based on the same information (Remark~\ref{rem:minimax}). For the original residual history, optimizing Liesen's truncated RQ construction does not improve the canonical prefix upper enclosure (Corollary~\ref{cor:order}). These are information limits for spectral-gap estimation, not predictions of the remaining GMRES convergence of a fixed system.

\section{A Jacobi representation for gap computation}
\label{sec:jacobi}

The preceding sections characterize the optimal spectral gaps associated with prescribed GMRES residual histories and the uncertainty remaining when only incomplete Arnoldi information is available. These results involve canonical gaps defined implicitly by the phase equation $F_k(t)=\pi$. We now give an equivalent representation through the largest eigenvalue of a real symmetric tridiagonal (Jacobi) matrix. This representation provides an alternative way to compute the optimal gaps and the endpoints of the completion intervals without forming the unitary Hessenberg factors. It also connects the monotonicity of the prefix gaps to eigenvalue interlacing and yields a lower gap bound under uniform restrictions on the cosines, which is used in Section~\ref{sec:gmres-fov}. The computational alternatives are examined in Sections~\ref{sec:operational} and~\ref{sec:numerics}.

Because the canonical paraorthogonal
polynomial has real coefficients, its
zeros on the unit circle are symmetric
under conjugation. Under the
Delsarte--Genin substitution
\cite{DelsarteGenin1988}
$x=\cos(\theta/2)$, the polynomial
$P_{n+1}^{\mathrm{can}}$ in
\eqref{eq:prefpoly} has a real-line
counterpart $p_{n+1}$ satisfying
the monic recurrence
\begin{equation}\label{eq:jacrec}
	\begin{gathered}
		p_0=1,\qquad p_1=x,\qquad
		p_2=x^2-\frac{1-c_1}{2},\\
		p_{k+1}=xp_k-
		\frac{(1+c_{k-1})(1-c_k)}4p_{k-1},
		\qquad k\ge2.
	\end{gathered}
\end{equation}
Consequently,
$p_{n+1}(x)=\det(xI-J_{n+1})$,
where $J_{n+1}$ is the real symmetric
zero-diagonal Jacobi matrix with
squared subdiagonal entries
\begin{equation}\label{eq:jacentries}
	a_1^2=\frac{1-c_1}{2},
	\qquad
	a_k^2=
	\frac{(1+c_{k-1})(1-c_k)}4,
	\quad k\ge2.
\end{equation}
Its eigenvalues lie in $(-1,1)$, and
\begin{equation}\label{eq:jacgap}
	\begin{gathered}
		\spec(-Q_n)=
		\bigl\{e^{2i\arccos\lambda}:
		\lambda\in\spec(J_{n+1})\bigr\},\\
		\varphi_n=
		4\arccos\lambda_{\max}(J_{n+1}).
	\end{gathered}
\end{equation}
The gap formula in \eqref{eq:jacgap} applies to any canonical cosine sequence. In particular, using the Schur moduli $\chi_j$ of the complete original GMRES residual history gives the optimal gap $2t^*$ of Corollary~\ref{cor:observed}. More generally, for an observed cosine prefix $c_1,\ldots,c_n$, the construction gives its canonical prefix gap $2t_n$, the upper endpoint of the completion interval when unseen steps remain. Extending that prefix with zero cosines through the prescribed final grade gives the lower endpoint $2t_{\min}$ of Theorem~\ref{thm:completion}. For Liesen's QR construction, $2t_n=\varphi_n$, with the cosines determined by the auxiliary residual history (Lemma~\ref{lem:aux}).

The matrices $J_{n+1}$ are leading
principal submatrices of $J_{n+2}$.
Cauchy interlacing therefore shows
that their largest eigenvalues are
nondecreasing, giving an alternative
spectral explanation for the decrease
of the canonical prefix gaps.
The strict decrease was established
in Corollary~\ref{cor:decreasing}.

The squared subdiagonal entries also
form a chain sequence:
\begin{equation}\label{eq:chain}
	a_k^2=(1-g_{k-1})g_k,
	\qquad
	g_0=0,\qquad
	g_k=\frac{1-c_k}{2}
	\in(0,\tfrac12].
\end{equation}
This connects the representation
to classical chain-sequence theory
\cite{Chihara1978,Martinez2018}.

Finally, for constant cosines
$c_j=c\in[0,1)$, \eqref{eq:jacentries}
gives
\[
a_1^2=\frac{1-c}{2},
\qquad
a_k^2=b^2:=\frac{1-c^2}{4}
\quad(k\ge2).
\]
Since $a_1^2\le2b^2$, the positive
vector $v=(1/\sqrt2,1,\ldots,1)^T$
satisfies $J_{n+1}v\le2bv$.
The Perron--Frobenius comparison,
together with the largest eigenvalue
of the trailing constant-coefficient
principal submatrix, gives
\[
2b\cos\left(\frac{\pi}{n+1}\right)
\le\lambda_{\max}(J_{n+1})\le2b.
\]
Consequently, by \eqref{eq:jacgap},
the canonical gaps decrease to
the Geronimus value
$4\arcsin c$ \cite{SimonOPUC}.

Together with the parameter monotonicity
of Theorem~\ref{thm:completion}(i),
this yields, for every $0\le c_*<1$,
\[
c_j\ge c_*\quad(1\le j\le n)
\quad\Longrightarrow\quad
\varphi_n\ge4\arcsin c_*.
\]
For related finite-degree estimates
under more restrictive parameter
assumptions, see
\cite[Lemma~2.1]{Simanek2012}.
This uniform lower bound will be
used in Section~\ref{sec:gmres-fov}.

\section{What the results imply for GMRES}
\label{sec:gmres}

The preceding sections characterize the
canonical spectral gap, its optimality over
coefficient phases, and the information
about its final value contained in incomplete
Arnoldi data. They also provide computable
representations and improved bounds within
Liesen's framework.

We now clarify the consequences for GMRES.
In particular, we distinguish exact
spectral-gap enclosures from convergence
forecasts, identify what additional
information about the operator can provide,
and keep track of the original and auxiliary
residual histories.

\subsection{An enclosure, not a forecast}
\label{sec:gmres-enclosure}

At step $n$, the first $n$ Givens cosines
of Liesen's QR construction determine
the canonical prefix gap
$\varphi_n=2t_n$.
These cosines correspond to the auxiliary
GMRES residual history, as described
in Lemma~\ref{lem:aux}.

If the final grade $d$ is known,
Theorem~\ref{thm:completion} and
Corollary~\ref{cor:matrixinterval}
give the sharp enclosure
\begin{equation}\label{eq:prefixfinal}
	2t_{\min}\le\varphi\le\varphi_n,
	\qquad
	F_n(t_{\min})+(d-1-n)t_{\min}=\pi.
\end{equation}
When $n<d-1$, the lower endpoint is
attained and the upper endpoint is
a supremum, not an attainable value,
in the unrestricted completion model.
When $n=d-1$, the final gap is known.

If only an upper bound $d\le N$
is available, replacing $d-1-n$
by $N-1-n$ gives a valid, possibly
more conservative lower bound.
Additional constraints on the unseen
cosines can refine the enclosure
through Theorem~\ref{thm:completion}(iii).

The interval provides a precise
test for a prescribed gap threshold
$\gamma$. If $2t_{\min}\ge\gamma$,
every compatible completion has
a final gap at least $\gamma$;
if $\varphi_n\le\gamma$, every
completion has a final gap at most
$\gamma$. When
$2t_{\min}<\gamma<\varphi_n$,
Corollary~\ref{cor:matrixinterval}
provides compatible completions
on either side of the threshold.

These are statements about the
information contained in the prefix,
not predictions of the future
residuals of a fixed system.

\subsection{Operator information}
\label{sec:gmres-fov}

The completion bounds can be narrowed
when additional information about the
operator is available. By
Lemma~\ref{lem:aux}, the Givens cosines
of Liesen's QR construction are related
to the residual reductions of the
auxiliary problem $(A,Ar_0)$.

At every unreduced step, the
one-step GMRES minimization gives
\begin{equation}\label{eq:antieig}
	c_j\ge
	\mu(A):=
	\min_{Ax\ne0}
	\frac{|x^*Ax|}
	{\|x\|_2\,\|Ax\|_2}
	\ge
	\frac{\dist(0,\WW(A))}{\|A\|_2}.
\end{equation}
Here $\mu(A)$ is the total
antieigenvalue \cite{Gustafson2012}.
The first inequality follows because
the GMRES residual norm cannot exceed
the minimum obtained by a single
correction along the current residual.
The second is the elementary
field-of-values estimate; see also
the classical GMRES convergence
analysis \cite{EiermannErnst2001}.
In finite dimensions,
$\mu(A)>0$ exactly when
$0\notin\WW(A)$.

A uniform lower bound
$c_j\ge c_*$ therefore restricts
the admissible cosine tails in
Theorem~\ref{thm:completion}(iii).
It also yields a lower bound on
the final canonical gap:
$\varphi\ge4\arcsin c_*$,
as established in
Section~\ref{sec:jacobi}.

For $0<c_*<1$, inserting this
inequality into Liesen's QR bound
\cite[(4.17)]{Liesen2000} gives
\begin{equation}\label{eq:rate}
	\frac{\|r_k\|_2}{\|r_0\|_2}
	\le
	\frac{4\kappa_2(R)}
	{(1-c_*^2)^{-k/2}-1}.
\end{equation}
Taking
$c_*=\dist(0,\WW(A))/\|A\|_2$
recovers the classical
field-of-values convergence factor
$(1-c_*^2)^{1/2}$, here with the
additional prefactor arising from
Liesen's QR bound.

Thus uniform operator information
can strengthen the spectral-gap
enclosure, but the resulting
convergence factor reproduces a
classical rate rather than
establishing a new one.

\subsection{Computation and normalization}
\label{sec:operational}

The spectral quantities entering
these results can be computed without
solving a unitary eigenvalue problem.

For Liesen's QR factor, the
nonnegative-cosine normalization is
already gap-optimal
(Corollary~\ref{cor:optimal}).
For the RQ factor, the phase rule
of Proposition~\ref{prop:rqopt}
attains the largest possible gap;
the corresponding value $2t^*$
is determined by the complete
original residual history.

The canonical gap can be computed
as the root of the scalar phase
recurrence \eqref{eq:F}, or through
the Jacobi representation
\eqref{eq:jacgap}.
The latter involves the largest
eigenvalue of a real symmetric
tridiagonal matrix, for which each
Sturm count costs $O(n)$ operations.
The numerical costs of these
alternatives are examined in
Section~\ref{sec:numerics}.

These computations do not constitute
a new GMRES solver. In particular,
the improved RQ bound of
Corollary~\ref{cor:rqbound} depends
on the complete residual history
and is therefore an a posteriori
statement, not a certified
prediction during an incomplete run.

\subsection{Which equivalence class is monitored}
\label{sec:gmres-class}

A final distinction is essential
when interpreting spectral-gap
quantities during GMRES.

The QR prefix gap $\varphi_n$
is determined by the first $n$
residual ratios of the auxiliary
problem $(A,Ar_0)$, not by the
original residual history
(Lemma~\ref{lem:aux} and
Remark~\ref{rem:twoclasses}).
Consequently, the gap-dependent
factor $\cos(\varphi_n/4)$
summarizes the auxiliary history;
it is not itself a measure of
the observed residual reductions
of the original problem.

For right preconditioning, the
operator to which this analysis
applies is $B=AP^{-1}$.
The corresponding auxiliary
history is therefore that of
$(B,Br_0)$, and any operator-based
estimates must likewise be
formed for $B$.

Whether the QR prefix gap
provides useful information about
the remaining iterations of the
original problem, beyond that
contained in the observed residuals,
is not settled by the theoretical
results. Section~\ref{sec:numerics}
examines this question empirically.

\section{Numerical experiments}
\label{sec:numerics}

The preceding sections establish optimality and sharpness results for Liesen's spectral-gap bounds, but these theoretical conclusions do not by themselves show how informative the gaps are along actual GMRES runs or how useful their computation may be in practice. The experiments therefore have two complementary purposes. For the information-limit question, E1 verifies the numerical realization of the sharp completion bounds, E2 examines the observed gaps and completion intervals along actual Arnoldi trajectories, E3 investigates a possible predictive use of the QR prefix gap, and E4 measures the cost of monitoring it. For the optimality question, separate constructed examples illustrate how much the optimal RQ normalization can strengthen Liesen's bound and what limitations remain.

\subsection{Experimental design and validation}

This subsection describes the test problems, the experimental protocol, and the validation of the implementation.

The test problems are specified in Table~\ref{tab:problems}: one-dimensional upwind convection--diffusion (E1, E2), the Grcar matrix (E2), the variable-coefficient fractional diffusion problem of Donatelli, Mazza and Serra-Capizzano \cite{DMS2016} (E1, E3, E4), and two-dimensional upwind convection--diffusion (E4). Unless stated otherwise, all runs use WZ--GMRES with $x_0=0$, stopping tolerance $10^{-8}$ on the relative residual, and iteration cap $\min(N,500)$. For the fractional problem, the preconditioners P1 and P2 of \cite{DMS2016} are applied from the right, so that GMRES acts on $B=AP^{-1}$; our implementation reproduces the iteration counts in \cite[Table~1]{DMS2016}. The twelve coefficient fields (Table~\ref{tab:fields}) were selected by a stratified rule fixed in the protocol, four per stratum, independently of any result of this study. Gaussian random right-hand sides are drawn with MATLAB's \texttt{randn}, the generator being reset by \texttt{rng(seed,'twister')} before each run; they are not normalized.
A diagnostic subset of \EthreeRefDiag{} E3 runs, fixed in the protocol before production, comprises all 12 selected coefficient fields, both values of $\nu$ and $\beta$, and all four preconditioning classes, restricted to $N=512$ and the Gaussian-pulse right-hand side. This subset is used in Section~\ref{sec:numerics-e2} to examine gap trajectories along actual runs; the full E3 design is described in Section~\ref{sec:numerics-e3}.

\begin{table}[!htbp]\centering\scriptsize
	\setlength{\tabcolsep}{3pt}
	\caption{Test problems. With $h=1/(n+1)$, $\mathrm{tridiag}(-1,2,-1)$ and the upwind difference $\mathrm{bidiag}(-1,1)$ (subdiagonal, diagonal) are of order $n$; the convection--diffusion and Grcar matrices are scaled to unit $1$-norm. A class P@$\mu$ pairs the preconditioner P (or none) with the fractional order $\mu$.}
	\label{tab:problems}
	\begin{tabular}{@{}>{\raggedright\arraybackslash}p{0.15\linewidth}>{\raggedright\arraybackslash}p{0.46\linewidth}>{\raggedright\arraybackslash}p{0.35\linewidth}@{}}\toprule
		Problem & Matrix & Sizes, parameters, right-hand sides\\\midrule
		1D convection--diffusion (E1, E2) &
		$-\varepsilon u''+u'$ on $(0,1)$, $u(0)=u(1)=0$, first-order upwind: $\varepsilon h^{-2}\,\mathrm{tridiag}(-1,2,-1)+h^{-1}\mathrm{bidiag}(-1,1)$, $n=N$ &
		$N\in\{512,2048,8192\}$; $\varepsilon\in\{0.1,0.01\}$; $b=\mathbf 1$ and Gaussian $b$ (seeds 1, 2). E1: $N=512$, $\varepsilon=0.01$\\[3pt]
		Grcar (E2) &
		Toeplitz; $-1$ on the subdiagonal, $1$ on the main and the first three superdiagonals &
		$N\in\{512,2048,8192\}$; $b=\mathbf 1$ and Gaussian $b$ (seeds 1, 2)\\[3pt]
		Fractional diffusion (E1, E3, E4) &
		$A=\nu I+D_+T_\mu+D_-T_\mu^T$ \cite[(5)]{DMS2016}, $T_\mu=-[g_{i-j+1}]_{i,j=1}^N$, $g_k=(-1)^k\binom{\mu}{k}$ for $k\ge0$, $g_k=0$ for $k<0$; $D_\pm=\diag(1+\beta f_\pm(x_i))$, $x_i=2i/(N+1)$, fields $f_\pm$ in Table~\ref{tab:fields}. Preconditioners \cite[(12), (13)]{DMS2016}: P1 $=\nu I+D_+E+D_-E^T$, $E$ upper bidiagonal with diagonal $1$ and superdiagonal $-1$; P2 $=\nu I+(D_++D_-)\,\mathrm{tridiag}(-1,2,-1)$ &
		E3: $N\in\{512,2048,8192\}$; $\nu\in\{0.01,0.1\}$; $\beta\in\{0.4,0.8\}$; classes P1@1.4, P1@1.8, P2@1.2, none@1.4; all 12 fields; Gaussian pulse $b_i=\nu\exp(-(x_i-1.2)^2/(2\cdot0.08^2))$ and Gaussian $b$ (seeds 1, 2). E1: P1@1.4, S001, $\nu=0.01$, $\beta=0.8$, pulse, $N=512$. E4: all four classes, S001, $\nu=0.01$, $\beta=0.8$, pulse, $N=8192$\\[3pt]
		2D convection--diffusion (E4) &
		$-\varepsilon\Delta u+(1,1)\cdot\nabla u$ on $(0,1)^2$, $u=0$ on the boundary, first-order upwind on an $n\times n$ grid: $\varepsilon h^{-2}(I\otimes L+L\otimes I)+h^{-1}(I\otimes G+G\otimes I)$, $L=\mathrm{tridiag}(-1,2,-1)$, $G=\mathrm{bidiag}(-1,1)$ &
		$n=128$ ($N=16{,}384$); $\varepsilon=0.01$; $b=\mathbf 1$\\
		\bottomrule
	\end{tabular}
\end{table}

\begin{table}[!htbp]\centering\scriptsize
	\setlength{\tabcolsep}{4pt}
	\caption{Coefficient fields of the fractional problem on $(0,2)$, four per stratum. Smooth fields: $f_\pm(x)=\sin(j_\pm\pi x/2+\phi_\pm)$, with entries $(j_\pm,\phi_\pm)$. One-jump fields: piecewise constant, written as left value$\,\to\,$right value at the jump point.}
	\label{tab:fields}
	\begin{tabular}{@{}lll|lll|lll@{}}\toprule
		\multicolumn{3}{@{}c|}{smooth, $j_+=1$} & \multicolumn{3}{c|}{smooth, $j_+=3$} & \multicolumn{3}{c@{}}{one-jump}\\
		Field & $f_+$ & $f_-$ & Field & $f_+$ & $f_-$ & Field & $f_+$ & $f_-$\\\midrule
		S001 & $(1,0)$ & $(1,\pi/4)$ & S141 & $(3,0)$ & $(1,0)$ & P001 & $-1\to1$ at $0.5$ & $1\to-1$ at $0.8$\\
		S006 & $(1,0)$ & $(2,\pi/4)$ & S146 & $(3,0)$ & $(2,0)$ & P006 & $1\to-1$ at $0.5$ & $-1\to1$ at $1.5$\\
		S011 & $(1,0)$ & $(3,\pi/4)$ & S151 & $(3,0)$ & $(3,\pi/4)$ & P011 & $-1\to0$ at $0.5$ & $0\to-1$ at $1.2$\\
		S016 & $(1,\pi/4)$ & $(1,\pi/2)$ & S156 & $(3,\pi/4)$ & $(1,\pi/4)$ & P016 & $1\to-1$ at $0.8$ & $-1\to1$ at $0.5$\\
		\bottomrule
	\end{tabular}
\end{table}

The E1--E4 experiments follow a protocol fixed before the production runs, including pre-specified decision rules for E3. One numerical tolerance was amended during validation, and the change was recorded before any production result was obtained.

Claude (Anthropic) and ChatGPT (OpenAI) assisted in developing parts of the numerical validation harness and verification scripts; the resulting code was reviewed, tested, and corrected by the author.

Before conducting the experiments, we independently checked the numerical procedures on which the results depend. The spectral gaps evaluated during WZ--GMRES were compared with independent calculations based on the phase equation \eqref{eq:F} and Sturm bisection, with agreement to $5\cdot10^{-11}$. The gap identified by Theorem~\ref{thm:largest} was checked against direct eigenvalue computations for the corresponding unitary factor, with agreement to $2\cdot10^{-12}$. Finally, the inverse-Hessenberg construction of Lemma~\ref{lem:realize} reproduced prescribed Hessenberg prefixes and Givens cosine tails to rounding accuracy.

Protocols, code, frozen data, validation records,
and full analysis reports are maintained in a
version-controlled repository, from which all
numerical values reported here are generated.
A curated reproducibility archive will be
deposited before publication.

\FloatBarrier
\subsection{Sharpness of the completion interval (E1)}

How much uncertainty about the final spectral gap remains after observing an Arnoldi prefix from an actual problem? E1 examines the width of the theoretically sharp completion interval of Theorem~\ref{thm:completion} and Corollary~\ref{cor:matrixinterval}, and checks whether the inverse-Hessenberg construction of Lemma~\ref{lem:realize} realizes its predicted endpoint behavior accurately in finite precision.

\begin{figure}[!htbp]\centering
	\includegraphics[width=0.85\linewidth]{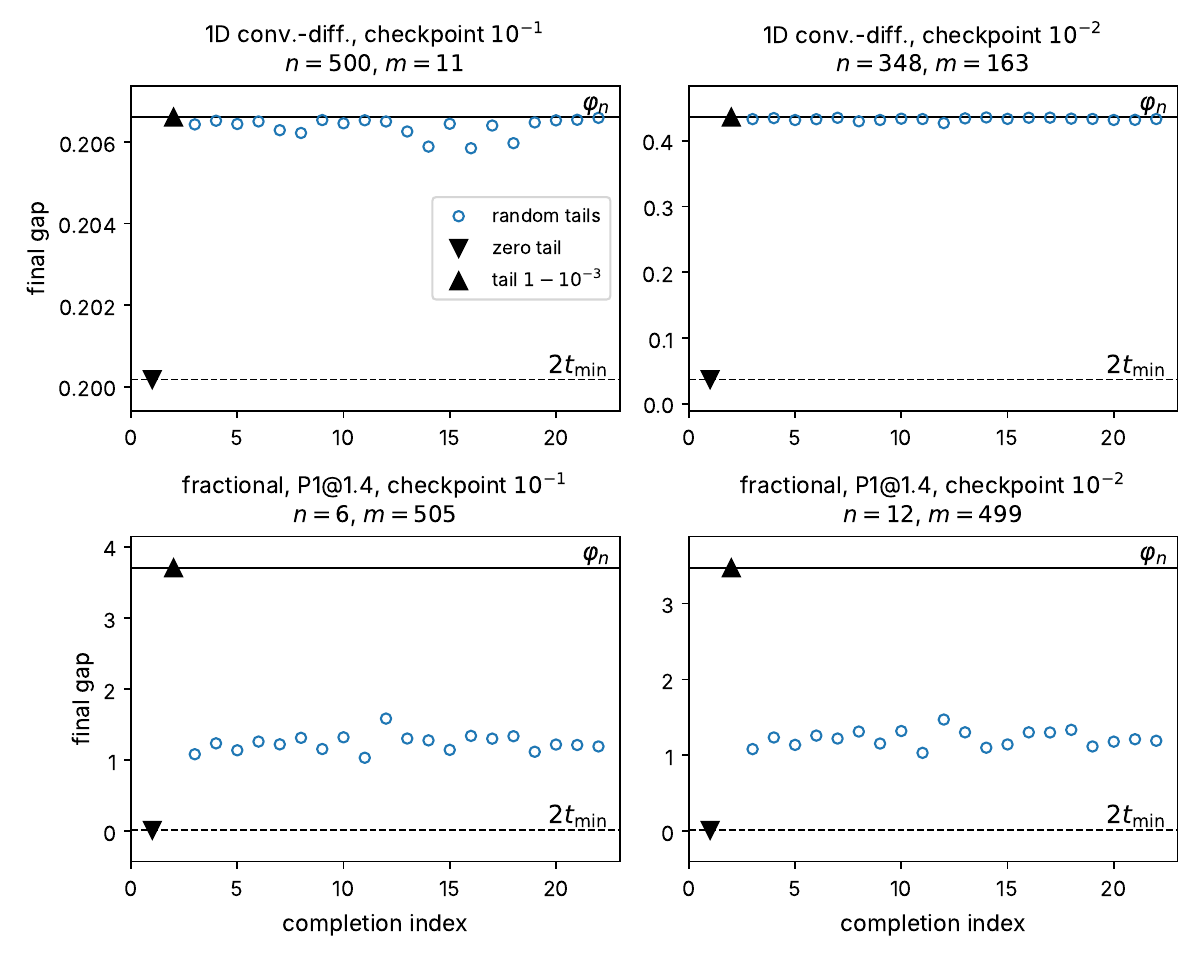}
	\caption{E1: final gap of each constructed completion
		(1: zero tail, 2: tail $1-10^{-3}$, 3--22: random tails),
		compared with the lower bound $2t_{\min}$ (dashed)
		and the prefix gap $\varphi_n$ (solid).}
	\label{fig:E1}
\end{figure}

For WZ--Arnoldi prefixes taken at the first crossings
of $10^{-1}$ and $10^{-2}$, we constructed
22 completions per prefix using
Lemma~\ref{lem:realize}: one with a zero tail, one
with all unseen cosines equal to $1-10^{-3}$, and
20 with uniformly random tails
(Table~\ref{tab:E1}, Figure~\ref{fig:E1}).

All \EoneN{} constructed final gaps lie within the
predicted bounds $[2t_{\min},\varphi_n]$
(violations: \EoneViol). The zero-tail completion
attains the lower endpoint $2t_{\min}$ to rounding,
while the near-unit tail comes within
$\EoneUnitGap$ of the upper endpoint $\varphi_n$.
This is the expected behavior: when $m>0$,
Theorem~\ref{thm:completion} identifies
$\varphi_n$ as a supremum rather than a maximum.
These results verify, to numerical accuracy, the endpoint constructions underlying the theoretically sharp interval.

The random tails produce additional interior
gap values, illustrating that different
completions of the same prefix can lead to
different final gaps. These samples are not
intended as a model of actual Arnoldi
continuations.

Two features of the interval are worth noting.
For the short fractional prefixes ($n=6$ and $12$),
the same observed prefix admits final gaps ranging
from about $\EoneShortLo$ to $\EoneShortHi$,
showing directly that the prefix does not determine
the final gap. By contrast, when only a few steps
remain, the interval becomes narrow; in our data,
its relative width is $\EoneFewW$ for $m=\EoneFewM$. Thus, in these examples, early prefixes can be compatible with widely different final gaps, whereas the completion interval becomes substantially narrower in the case with only a few unseen steps.

\begin{table}[!htbp]\centering\scriptsize
	\setlength{\tabcolsep}{3pt}
	\caption{E1: bounds $2t_{\min}$ and $\varphi_n$, and
		final gaps of the constructed completions ($d=512$).}
	\label{tab:E1}
	\begin{tabular}{llrrrrrrl}\toprule
		Source & checkpoint & $n$ & $m$ & $2t_{\min}$ & $\varphi_n$ & zero tail & tail $1-10^{-3}$ & random tails\\\midrule
		\input{tab_E1.tex} 
		\bottomrule
	\end{tabular}
\end{table}

\FloatBarrier
\subsection{Behavior along actual runs (E2 and the E3 diagnostic subset)}
\label{sec:numerics-e2}

A gap that appears to stabilize during an Arnoldi run might be interpreted as an accurate estimate of its final value. Along actual Arnoldi trajectories, how close is the observable prefix gap to the final gap, and is this behavior accompanied by a narrow, theoretically guaranteed completion interval?

\begin{figure}[!t]
	\centering
	\includegraphics[width=0.78\linewidth]{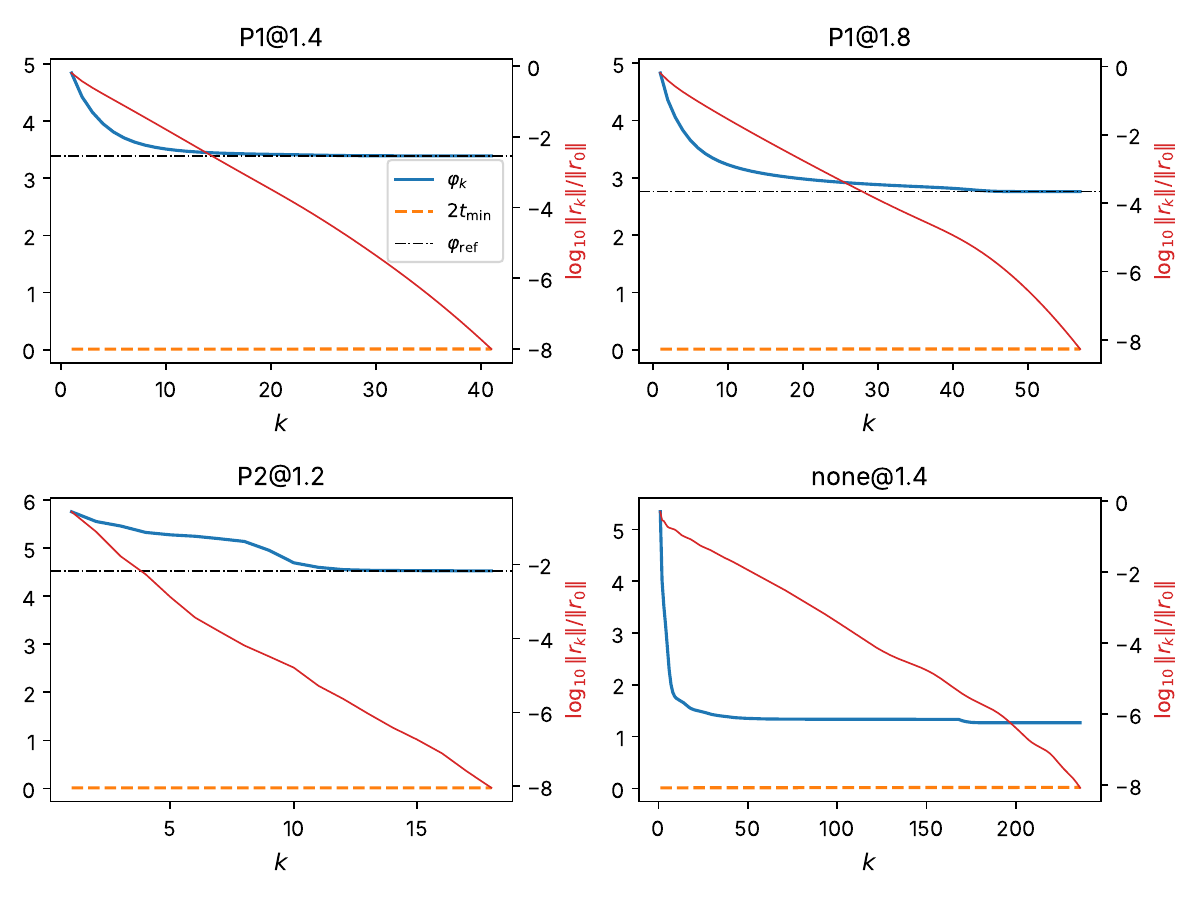}
	\caption{E3 diagnostic runs (field S001,
		$N=512$, $\nu=0.01$, $\beta=0.8$,
		pulse right-hand side; selection fixed
		before plotting): the observable gap
		$\varphi_k$, the lower completion bound
		$2t_{\min}$ computed with $N-1-k$
		unseen steps, the full-grade reference
		$\varphi_{\mathrm{ref}}$ where reliable
		(not available for the unpreconditioned
		run), and the relative residual
		(right axis).}
	\label{fig:traj}
\end{figure}

We distinguish the behavior of the
observed prefix gap along a particular
trajectory from the uncertainty
guaranteed by the completion interval.
The former describes the actual run;
the latter accounts for all admissible
continuations in the unrestricted model
of Section~\ref{sec:realize}.

When an offline full-grade reference
$\varphi_{\mathrm{ref}}$ is reliable,
the observable $\varphi_k$ often
approaches it well before termination
(Figure~\ref{fig:traj}).
References were computed independently
using Householder and CGS2 Arnoldi
and accepted only when the two
calculations agreed.

For the Grcar matrix, the median
relative excess
\[
E_k=
\frac{\varphi_k-\varphi_{\mathrm{ref}}}
{\varphi_{\mathrm{ref}}}
\]
is $\EtwoGrcarA$, $\EtwoGrcarB$,
and $\EtwoGrcarC$ at the residual
checkpoints $10^{-1}$, $10^{-2}$,
and $10^{-3}$, respectively.
For the preconditioned fractional
problems, the median lies between
$\EthreeEkLo$ and $\EthreeEkHi$,
decreasing at later checkpoints.
Convection--diffusion behaves
differently: $\varphi_k$ decreases
in plateaus and remains far from
$\varphi_{\mathrm{ref}}$ at early
checkpoints.

This apparent stabilization does
not necessarily imply a narrow
theoretical enclosure. In runs
with many unseen steps, the
relative interval width
$(\varphi_k-2t_{\min})/\varphi_k$
remains close to $1$: its median
lies between $\EthreeWNLo$ and
$\EthreeWNHi$ in the fractional
diagnostic runs and equals
$\EtwoGrcarW$ for Grcar.
The reason is structural:
without additional information,
the observed prefix cannot rule
out future complete stagnation
(Remark~\ref{rem:residualreading}).

The enclosure becomes narrower
when relatively few steps remain.
For example, in convection--diffusion
at $N=512$ near termination, the
relative widths are
$\EtwoNarrowLo$--$\EtwoNarrowHi$;
the short remaining tails in E1
show the same effect.

Additional operator information
can reduce the uncertainty.
For the preconditioned fractional
problems, using a field-of-values
estimate for the lower bound on
unseen cosines reduces the median
relative widths to
$\EthreeWWLo$--$\EthreeWWHi$.
However, the quantity $\delta/M$
was estimated numerically rather
than certified, so these widths
are diagnostic estimates, not
rigorous enclosures.
For convection--diffusion and
Grcar, this information is
unhelpful ($\delta/M\approx
\EtwoDeltaM$ and $\delta=0$).

Finally, the full-grade references
were reliable in
$\EtwoRefRel/\EtwoRefDiag$ E2 runs
and $\EthreeRefRel/\EthreeRefDiag$
E3 diagnostic runs. The
$\EthreeRefFail$ failures occurred
only in smooth-coefficient fields
and in runs of atypical length.
Consequently, the reported
fractional-problem values of $E_k$
describe only the runs with
reliable references, rather than
the complete diagnostic sample.
Thus, an observed prefix gap may approach its final value well before termination, while the same available information still admits widely different final gaps across compatible problems. Apparent stabilization should therefore not be confused with certified accuracy.

\FloatBarrier
\subsection{Predicting the remaining iterations (E3)}
\label{sec:numerics-e3}

E2 shows that the observable QR prefix gap can
approach its final value well before termination.
We now test a possible operational interpretation:
does extrapolation based on this gap predict the
number of remaining GMRES iterations more accurately
than extrapolation from the observed residual history?
E3 addresses this specific question rather than proposing a new convergence predictor. It tests a quantitative extrapolation of the remaining iterations; it does not test the comparative use proposed in Liesen's Heuristic~5.1, such as ranking preconditioners early in the run.

The E3 campaign comprises 12 coefficient fields from three strata, matrix sizes $N\in\{512,2048,8192\}$, two values each of $\nu$ and the field amplitude $\beta$, four preconditioning classes, and three right-hand sides, for a total of $1{,}728$ runs. The stopping tolerance is $10^{-8}$, with an iteration cap of $\min(N,500)$.

At the first crossings of the relative residual
thresholds $10^{-1}$, $10^{-2}$, and $10^{-3}$,
we compared two heuristic estimates of the
remaining iterations needed to reach $10^{-8}$.
The gap-based estimator uses the rate factor
$\cos(\varphi_k/4)$ appearing in Liesen's QR
bound, without the additional quantities and
hypotheses of that rigorous bound. The baseline
uses the observed residual-history factor
\[
\left(
\frac{\|r_k\|}{\|r_{k-3}\|}
\right)^{1/3}.
\]
Both estimators are evaluated according to the
extrapolation protocol specified before the
production runs. Since the baseline requires
three observed steps, checkpoints reached at
$k\le2$ are excluded by design.

Of the \EthreeAttempted{} checkpoint records
at target $10^{-8}$, \EthreeEarly{} correspond
to these early crossings and \EthreeCensored{}
are censored by the \EthreeCapped{} capped
unpreconditioned runs, leaving
\EthreeEvaluable{} evaluable records.

We measure prediction error by
\[
e=\log_2
\left(\frac{\text{predicted remaining iterations}}
{\text{actual remaining iterations}}\right)
\]
and define $D$ as the difference between the
median absolute errors of the gap-based and
residual-based estimators, respectively.
The pre-specified decision categories are
``baseline better'' ($D>0.25$),
``equivalent'' ($|D|\le0.25$), and
``gap better'' ($D<-0.25$).
Here ``equivalent'' denotes only a practical
error margin, not a statistical equivalence
conclusion.

The gap-based estimator is not favored in
any comparison cell (Table~\ref{tab:E3}).
Of the cells, \EthreeBB{} are classified as
``baseline better'', all at checkpoint
$10^{-1}$, and \EthreeEq{} as ``equivalent''.
Moreover, $D>0$ in every cell.
The gap-based estimates tend to underestimate the remaining iterations, with median signed errors between $\EthreeSignLo$ and $\EthreeSignHi$. This observed optimism is qualitatively consistent with the decrease of the QR prefix gap (Corollary~\ref{cor:decreasing}), but it is not a consequence guaranteed by that result: the extrapolation is heuristic, and the QR gap reflects the auxiliary residual history.

The qualitative classifications remain unchanged
in the secondary comparisons at target $10^{-6}$,
with a five-step residual-history window, and
against the rate estimator from the earlier
calibration study. Exploratory field-cluster
bootstrap, leave-one-field-out, and
stratum-weighted recomputations also preserve
the qualitative comparison. The additional
analyses, robustness checks, and per-run plots
are maintained with the research materials and
are available from the corresponding author on request.
Because the coefficient fields were reused
from calibration, these findings remain
exploratory.

The interpretation requires distinguishing
the two GMRES residual histories.
By Lemma~\ref{lem:aux} and
Remark~\ref{rem:twoclasses}, applied to the
right-preconditioned operator $B=AP^{-1}$,
the QR prefix gap $\varphi_k$ is determined
by the first $k$ residual ratios of the
auxiliary problem $(B,Br_0)$.
It is the optimal gap associated with that
truncated auxiliary history, rather than
a quantity determined by the observed
residual history of $(B,r_0)$.

The theory therefore provides no general
guarantee that its extrapolation will
outperform a residual-based estimate.
The observed lack of improvement is an
empirical result for the tested problems
and estimators. It does not concern
$Q_{++}$ or the optimized RQ gap,
which were not tested in E3.

\begin{table}[!htbp]
	\centering
	\footnotesize
	\setlength{\tabcolsep}{4pt}
	\caption{E3, primary comparison
		(target $10^{-8}$): difference $D$ in
		median absolute log-error, with
		stratified field-cluster bootstrap
		intervals (exploratory).
		Parentheses give the fraction of
		runs for which the gap-based
		estimator has the smaller error.}
	\label{tab:E3}
	\begin{tabular}{llll}
		\toprule
		Class
		& checkpoint $10^{-1}$
		& checkpoint $10^{-2}$
		& checkpoint $10^{-3}$\\
		\midrule
		\input{tab_E3.tex} 
		\bottomrule
	\end{tabular}
\end{table}

\FloatBarrier
\subsection{Cost of monitoring (E4)}

E4 assesses the computational overhead of
evaluating the spectral-gap quantities during
WZ--GMRES. We compare identical iterations
with and without monitoring, using one thread
and the median of five timings.

In the three short preconditioned runs, the
measured full-monitoring timing differences
ranged from $-5.5\%$ to $+3.5\%$, with mixed
signs, and do not establish a consistent
overhead. Full monitoring increased the
runtime by $\EfourUnprecAll\%$ in the
unpreconditioned fractional problem and by
$\EfourCdAll\%$ in the two-dimensional
convection--diffusion problem, where
unmonitored timings varied by up to
$\EfourCdSpread\%$.
Sturm bisection alone added at most
$\EfourSturmLong\%$ in the long runs.

These measurements indicate that gap
monitoring can be inexpensive in the tested
settings, but they are point estimates for
one implementation and machine, not general
complexity or performance guarantees.
The complete timing results and the
corresponding analysis are available from
the corresponding author on request.

\FloatBarrier
\subsection{Optimal RQ normalization in constructed examples}
\label{sec:rqillus}

The preceding experiments concern the
information provided by Liesen's QR gap.
We now turn to the RQ normalization results
of Section~\ref{sec:rqopt}.
The following controlled examples illustrate
the improvement of the spectral-gap bound
under optimal normalization, as well as
its limitations. They are separate from
the protocol-defined E1--E4 campaign.
Constructed problems are used because the optimized RQ bound requires the complete original residual history and all of its Schur moduli, which are prescribed explicitly in these examples.

We construct problems with prescribed
GMRES residual histories.
Let
$1=\rho_0>\rho_1>\cdots>\rho_{d-1}>0$, $\rho_d=0$,
and choose phases $\theta_1,\ldots,\theta_d$.
Define
\[
|\eta_j|^2=\rho_{j-1}^2-\rho_j^2
\quad(1\le j<d),
\qquad
|\eta_d|=\rho_{d-1},
\]
and set
$\eta_j=|\eta_j|e^{i\theta_j}$.
Construct $\hat H$ from $\eta$ as in
Section~\ref{sec:rqopt}, compute its
positive-diagonal RQ factorization
$\hat H=\hat R\hat Q$, and take
\[
A=\hat Q,\qquad b=\eta.
\]

Since $\|\eta\|_2=1$ and
$\hat H\eta=e_1$, we have
$Ab=e_1$ by Lemma~\ref{lem:rqmoduli}.
Moreover,
$\hat He_j=e_{j+1}$ for $j<d$,
so
$Ae_j=\hat R^{-1}e_{j+1}$, $j<d$.
As $\hat Q$ has positive subdiagonal,
the Walker--Zhou basis of $(A,b)$
is the coordinate basis.
Consequently, its residual norms
satisfy
\[
\frac{\|r_k\|_2}{\|r_0\|_2}
=\rho_k
\]
exactly. Thus the prescribed
history and all $d-1$ cosines
entering the optimal gap $2t^*$
are known.

We compare Liesen's original bound
$B_{\mathrm L}$ \cite[(4.18)]{Liesen2000}
with the optimized bound $B_*$
of Corollary~\ref{cor:rqbound}.
Both are evaluated only for
$1\le k\le d$.
In all examples, the residual
immediately before termination
is at least $10^{-4}$.

Writing $\sigma_k=\rho_k/\rho_{k-1}$,
we consider three cases:
\begin{enumerate}[label=\textup{(\roman*)},leftmargin=2em]
	\item
	$d=16$, $\sigma_k=0.65$, and
	$\theta_j=\pi j^2/7$;
	
	\item
	$d=20$, $\sigma_k=0.95$ for
	$k\le8$ and $\sigma_k=0.45$
	thereafter, with the same phases;
	
	\item
	$d=16$, $\sigma_k=0.65$, and
	all $\eta_j$ real negative.
\end{enumerate}

\begin{table}[H]
	\centering
	\footnotesize
	\setlength{\tabcolsep}{3.5pt}
	\caption{Controlled RQ examples.
		The first $k$ with $B<1$ is the
		earliest iteration at which the bound
		becomes nontrivial; n.r.\ means
		not reached for $1\le k\le d$.
		The final columns report the ratios
		of Liesen's and the optimized bounds
		to the actual relative residual.}
	\label{tab:rqexamples}
	\begin{tabular}{@{}lcccccc@{}}
		\toprule
		Example & $d$ & $\hat\varphi$ & $2t^*$
		& first $k$: $B<1$
		& \multicolumn{2}{c}{$B$/actual
			($B_{\mathrm L}$ / $B_*$)}\\
		& & & &
		($B_{\mathrm L}$ / $B_*$)
		& $k=5$ & $k=10$\\
		\midrule
		(i) & 16 & 0.888 & 3.509
		& n.r.\ / 4 & 261 / 4.1 & 1054 / 3.4\\
		(ii) & 20 & 0.832 & 1.647
		& n.r.\ / 19 & 45 / 9.5 & 122 / 21\\
		(iii) & 16 & 3.509 & 3.509
		& 4 / 4 & 4.1 / 4.1 & 3.4 / 3.4\\
		\bottomrule
	\end{tabular}
\end{table}

The three examples highlight distinct
outcomes (Table~\ref{tab:rqexamples}).

In (i), Liesen's original bound
remains above one throughout the run,
whereas the optimized bound becomes
nontrivial at $k=4$.
From that point onward, it exceeds
the actual relative residual by a
factor between $3.1$ and $4.5$.

In (ii), optimal normalization
again improves the bound, but the
optimized bound does not track
the acceleration after step $8$.
At $k=15$, the ratios of the
original and optimized bounds
to the actual residual are
approximately $4\cdot10^3$
and $6\cdot10^2$, respectively.
This illustrates a limitation
of the global-gap bound for
strongly nonuniform residual histories.

In (iii), the two bounds coincide:
Liesen's positive-diagonal RQ
normalization is already optimal,
as predicted by
Theorem~\ref{thm:rqcriterion}
for real negative coordinates.

These examples illustrate
Proposition~\ref{prop:rqopt}
and Corollary~\ref{cor:rqbound};
they are not evidence about
typical behavior.
The construction and numerical
checks are reproducible from
scripts in the repository, including
verification of the prescribed
residual histories and the number
of cosines used.
Additional random checks of the
exact optimality criterion were
performed with verification scripts
maintained in the repository; their
results, which we do not interpret as
a general prevalence estimate, are
available from the corresponding
author on request.

\subsection{What the experiments establish}
\label{sec:establish}

The experiments distinguish what the QR prefix gap
guarantees from what it may suggest along a
particular Arnoldi trajectory. E1 numerically
reproduces the sharp lower completion bound and
approaches the upper supremum. Along actual runs,
the observable gap often approaches a reliable
full-grade reference well before termination,
yet the completion enclosure can remain nearly
as wide as the trivial one when many steps are
unobserved (E2 and E3 diagnostics). Additional
operator information can narrow this enclosure,
although the field-of-values estimates used here
were not certified. In the two longer runs, the unpreconditioned fractional problem and the two-dimensional convection--diffusion problem, the measured full-monitoring overheads were $\EfourUnprecAll\%$ and $\EfourCdAll\%$, respectively, while the short preconditioned runs showed small timing differences of mixed sign (E4).

In the pre-specified E3 comparison, extrapolation
based on the QR prefix gap showed no advantage
over a simple extrapolation of the original
residual history. This exploratory result concerns
the tested problem families and estimators, not
the predictive value of spectral information
in general. Separately, the controlled RQ examples
show that optimal normalization can substantially
improve Liesen's residual bound, but does not
ensure an accurate estimate when the convergence
rate changes markedly. Together, the experiments
illustrate the practical scope and limitations
of the theoretical results without establishing
a new convergence forecast or solver.

\section{Discussion}\label{sec:discussion}

Liesen's GMRES bounds use the largest spectral gap
of a unitary factor to describe the convergence
of a given run. We have investigated two questions:
how the gap can be optimized within the relevant
unitary representations, and how much information
about its final value is available during the
iteration.

The optimality question admits a complete answer
within the classes considered here. For the canonical 
real-negative Verblunsky coefficients, the distinguished 
gap is a largest gap at every finite degree. 
At fixed coefficient moduli, these phases
maximize the largest gap; when all interior moduli
are positive, angular rotations of the canonical
configuration are the only maximizers. Consequently,
Liesen's QR normalization, whose favorable spectral-gap behavior he observed numerically, is in fact optimal.
His positive-diagonal RQ normalization, by contrast,
is optimal precisely under the phase-alignment condition of Theorem~\ref{thm:rqcriterion} in the absence of stagnation, and
can otherwise yield an arbitrarily weaker gap
bound across admissible problems. The optimal RQ
normalization realizes the largest gap among all
unitary representatives of the original residual
history and yields a bound never weaker than Liesen's, determined by the complete original residual history.

The information question also has an exact answer
in the unrestricted completion model. For a given
coefficient prefix and final grade, the compatible
final gaps form the sharp interval characterized
by Theorem~\ref{thm:completion}, with an unattained
upper endpoint when unseen coefficients remain.
This provides a sharp answer, within the unrestricted prefix-only information model, to the gap-approximation question raised by Liesen \cite[Section~5.4]{Liesen2000}.
The canonical prefix gap is therefore an upper
bound on the final gap, while the interval
half-width is the minimax worst-case absolute
error achievable from the prefix alone
(Remark~\ref{rem:minimax}). Corollary~\ref{cor:matrixinterval}
establishes sharpness at the matrix level when
the operator and initial residual are allowed
to vary. For the early use of gap approximations proposed in Liesen's Heuristic~5.1, the sharp interval identifies what the observed prefix and final grade alone can certify, but does not establish whether intermediate gaps can nevertheless be useful for ranking preconditioners, as in his preconditioning experiments \cite[Section~6]{Liesen2000}; that comparative use was not tested in our experiments (Section~\ref{sec:numerics-e3}).
The Jacobi representation of
Section~\ref{sec:jacobi} also reduces computation
of the canonical gap to an extreme eigenvalue
of a real symmetric tridiagonal matrix.

These results have clear limitations. The optimized
RQ bound requires the complete original residual
history and is therefore an a posteriori statement.
Its fixed gap-dependent geometric factor does not
capture substantial changes in the local
convergence rate, as the controlled examples
illustrate (Section~\ref{sec:rqillus}).
Likewise, the unrestricted completion bounds do
not establish sharp uncertainty intervals for
structured matrix classes or for a prescribed
operator and initial residual. Uniform
field-of-values information recovers classical
convergence factors rather than improving them
(Section~\ref{sec:gmres-fov}). Experimentally,
the QR prefix gap sometimes approached its final
value early, although the guaranteed enclosure
remained wide; its extrapolation did not outperform
a residual-history baseline in the exploratory
comparison (Section~\ref{sec:establish}).
The QR prefix and optimized RQ gaps must also
be distinguished: the former reflects the
auxiliary GMRES history, whereas the latter
depends on the complete original residual history.

The polynomial literature provides important
precedents. Golinskii showed that, for measures
in the Szeg\H{o} class, the chord distances
between consecutive zeros of paraorthogonal
polynomials are bounded by $Cn^{-1/2}$, where $C$
depends on the measure \cite[Theorem~3]{Golinskii2002}.
Simanek analyzed the gap around
$1$ for slowly decaying negative Verblunsky
coefficients \cite{Simanek2012} and subsequently
improved Golinskii's spacing bounds
using a related phase recurrence
\cite{Simanek2020}. Castillo studied the
motion of individual paraorthogonal zeros
\cite{Castillo2019}, while work on gaps in the
essential spectrum concerns an asymptotic
spectral setting \cite{CMV2005}.
Theorems~\ref{thm:largest} and~\ref{thm:phase}
and Proposition~\ref{prop:equality} complement
these results: rather than bounding zero
spacings under conditions on the measure or
its coefficient sequence, they determine the
exact maximum of the largest gap over all
coefficient phases and boundary parameters at
prescribed moduli and, for positive moduli,
characterize the maximizers.

On the GMRES side, the characterization of
unitary GMRES-equivalent representations
and their spectral freedom is developed in
\cite{DMSS2014}; the positive-Schur-parameter
representative is associated with
\cite{Knizhnerman2000}.
The monograph \cite[\S5.7]{MeurantDuintjerTebbens2020}
notes that equivalent unitary matrices can
have very different spectra, without
optimizing their largest gaps.
Theorem~\ref{thm:completion} adds exact
prefix-completion bounds to this framework.

Several questions remain open and suggest directions for further research. Can additional information available during a run yield useful certified bounds for the optimized RQ gap beyond the sharp unrestricted prefix lower bound $2t_{\min}$? How should Liesen's second prefix approximation, based on the RQ factorization of $H_n=W_n^*AW_n$, be analyzed? This construction is not covered by Corollary~\ref{cor:order}. Finally, what are the sharp completion intervals under structural restrictions on the matrix or with a prescribed initial residual?

Addressing these questions would require investigating additional information or alternative constructions beyond those analyzed here. The present results provide a reference point for such investigations: they identify the strongest bound of Liesen's RQ form supported by a complete GMRES residual history and establish the sharp limits of what a prescribed Arnoldi prefix and final grade alone can determine about the final canonical spectral gap.

\section*{Funding and acknowledgments}

B. Carpentieri acknowledges support from the European Regional Development Fund (ERDF) 2021--2027 under Project AI4AM (EFRE1052). He is a member of the Gruppo Nazionale per il Calcolo Scientifico (GNCS) of the Istituto Nazionale di Alta Matematica (INdAM).

\section*{Data and code availability}

Protocols, source code, frozen datasets, validation
records, the scripts for all tables, figures and
the examples of Section~\ref{sec:rqillus}, and
additional numerical analysis reports are kept in a
version-controlled repository. A curated
reproducibility archive with a persistent
identifier will be deposited before publication; until then, the materials
are available from the corresponding author
on request.

\section*{Declaration of generative AI and AI-assisted technologies in the manuscript preparation process}

During the preparation of this work, the author used Claude (Anthropic) and ChatGPT (OpenAI) to restructure the initial draft, improve the readability of the text, and assist in checking mathematical derivations and numerical results. After using these tools, the author reviewed and edited the manuscript as needed and takes full responsibility for the content of the published article.

\setlength{\bibsep}{2pt plus 1pt}

\end{document}

%% file: numbers.tex
\newcommand{\EoneN}{88}
\newcommand{\EoneViol}{0}
\newcommand{\EoneUnitGap}{2\cdot10^{-4}}
\newcommand{\EoneShortLo}{0.012}
\newcommand{\EoneShortHi}{3.7}
\newcommand{\EoneFewM}{11}
\newcommand{\EoneFewW}{0.03}
\newcommand{\EtwoGrcarA}{0.16}
\newcommand{\EtwoGrcarB}{0.05}
\newcommand{\EtwoGrcarC}{0.015}
\newcommand{\EtwoNarrowLo}{0.54}
\newcommand{\EtwoNarrowHi}{0.94}
\newcommand{\EtwoDeltaM}{10^{-5}}
\newcommand{\EtwoGrcarW}{0.998}
\newcommand{\EtwoRefRel}{9}
\newcommand{\EtwoRefDiag}{9}
\newcommand{\EthreeAttempted}{5{,}184}
\newcommand{\EthreeEarly}{989}
\newcommand{\EthreeEvaluable}{4{,}094}
\newcommand{\EthreeCensored}{101}
\newcommand{\EthreeCapped}{34}

\newcommand{\EthreeBB}{3}
\newcommand{\EthreeEq}{9}
\newcommand{\EthreeSignLo}{-1.05}
\newcommand{\EthreeSignHi}{-0.03}

\newcommand{\EthreeRefRel}{162}
\newcommand{\EthreeRefDiag}{192}
\newcommand{\EthreeRefFail}{30}
\newcommand{\EthreeEkLo}{0.03}
\newcommand{\EthreeEkHi}{0.20}
\newcommand{\EthreeWNLo}{0.991}
\newcommand{\EthreeWNHi}{0.997}
\newcommand{\EthreeWWLo}{0.73}
\newcommand{\EthreeWWHi}{0.90}
\newcommand{\EfourUnprecAll}{20.3}
\newcommand{\EfourCdAll}{4.4}
\newcommand{\EfourCdSpread}{32}
\newcommand{\EfourSturmLong}{1.4}

%% file: tab_E1.tex
convection--diffusion & $10^{-1}$ & 500 & 11 & 0.2002 & 0.2066 & 0.2002 & 0.2066 & [0.2058, 0.2066]\\
convection--diffusion & $10^{-2}$ & 348 & 163 & 0.0371 & 0.4358 & 0.0371 & 0.4358 & [0.4267, 0.4353]\\
DMS16, P1@1.4 & $10^{-1}$ & 6 & 505 & 0.0124 & 3.7043 & 0.0124 & 3.7042 & [1.0319, 1.5829]\\
DMS16, P1@1.4 & $10^{-2}$ & 12 & 499 & 0.0126 & 3.4701 & 0.0126 & 3.4701 & [1.0319, 1.4707]\\

%% file: tab_E3.tex
P1@1.4 & 0.47 [0.42, 0.50] (6\%) & 0.17 [0.14, 0.19] (16\%) & 0.09 [0.05, 0.09] (13\%)\\
P1@1.8 & 0.50 [0.42, 0.57] (5\%) & 0.15 [0.15, 0.18] (16\%) & 0.10 [0.07, 0.11] (19\%)\\
P2@1.2 & 0.21 [0.19, 0.24] (7\%) & 0.12 [0.10, 0.15] (14\%) & 0.07 [0.07, 0.11] (14\%)\\
none@1.4 & 0.96 [0.93, 0.99] (6\%) & 0.14 [0.13, 0.15] (27\%) & 0.01 [0.01, 0.03] (39\%)\\